\documentclass[10pt]{amsart}
\usepackage{}
\usepackage{amsfonts}
\usepackage{amsfonts,latexsym,rawfonts,amsmath,amssymb,amsthm}
\usepackage[plainpages=false]{hyperref}
\usepackage{mathrsfs}
\RequirePackage{amsmath} \RequirePackage{amssymb}
\usepackage{enumitem}
\usepackage{fancyhdr}
\usepackage{amscd,latexsym,amsthm,amsfonts,amssymb,amsmath,amsxtra}
\usepackage{amscd,mathrsfs,latexsym,amsmath,amsthm,amssymb,amsxtra,}
\usepackage{latexsym,amsmath,amsthm,amssymb,amsxtra,mathrsfs}
\usepackage[all]{xy}
\usepackage{longtable}
\usepackage{verbatim}
\usepackage{bm}
\usepackage{mathtools}
\usepackage{color}
\usepackage{booktabs}
\usepackage{tabularx}
\usepackage[font=small,labelfont=small]{caption}



\numberwithin{equation}{section}
\newcommand{\al}{\alpha}

\newcommand{\beq}{\begin{equation}}
\newcommand{\eeq}{\end{equation}}
\newcommand{\beqs}{\begin{eqnarray*}}
\newcommand{\eeqs}{\end{eqnarray*}}
\newcommand{\beqn}{\begin{eqnarray}}
\newcommand{\eeqn}{\end{eqnarray}}
\newcommand{\beqa}{\begin{array}}
\newcommand{\eeqa}{\end{array}}

\def\lra{\longrightarrow}

\def\na{\nabla}

\def\bc{\begin{center}}
\def\ec{\end{center}}

\def\L{\Lambda}

\def\S{\Sigma}

\def\pr{\prime}

\def\cL{{\cal L}}

\def\tr{\rm tr}

\def\cL{{\mathcal L}}

\def\cS{{\mathcal S}}

\def\begeq{\begin{equation}}
\def\endeq{\end{equation}}
\def\and{\quad{\rm and}\quad}

\let\lra=\longrightarrow

\def\mapright\#1{\,\smash{\mathop{\lra}\limits^{\#1}}\,}

\def\Rm{\mathrm{Rm}}
\def\Ric{\mathrm{Ric}}

\def\tr{\mathrm{tr}}

\newtheorem{prop}{Proposition}[section]
\newtheorem{theo}[prop]{Theorem}
\newtheorem{lem}[prop]{Lemma}
\newtheorem{claim}[prop]{Claim}
\newtheorem{cor}[prop]{Corollary}
\newtheorem{rem}[prop]{Remark}

\begin{document}
\bibliographystyle{plain}

\title  {Classification of four dimensional cohomogeneity one shrinking gradient Ricci solitons}

\date{}

\author {Yuxing $\text{DENG}^*$ }
\author { Guohao $\text{WANG}$ }

    \thanks {* Supported by National Key R$\&$D Program of China 2022YFA1007600 and NSFC No. 12571059.}

\address{ Yuxing Deng\\School of Mathematics and Statistics, Beijing Institute of Technology,
Beijing, 100081, China\\
6120180026@bit.edu.cn}

\address{ Guohao Wang\\School of Mathematics and Statistics, Beijing Institute of Technology,
Beijing, 100081, China\\
3120245981@bit.edu.cn}

\begin{abstract}
    We classify all four dimensional cohomogeneity one shrinking gradient Ricci solitons. In the compact case, they must be Einstein or K\"ahler. In the noncompact case, after passing to a universal cover, such a shrinking gradient Ricci soliton is one of Gaussian shrinker, two cylinders $S^2\times \mathbb R^2$, $S^3 \times \mathbb R$, the FIK soliton.
\end{abstract}

\maketitle

%\tableofcontents

\section{Introduction}
A shrinking gradient Ricci soliton is a triple $(M,g,f)$ satisfying
\begin{equation}\label{eq:soliton}
 \Ric_g+\nabla^2 f=\lambda g,\qquad \lambda>0.
\end{equation}
The classification of complete solutions to \eqref{eq:soliton} is a fundamental problem in the study of singularities of the Ricci flow. In dimension four, the classification without additional geometric assumptions remains an open problem. In this paper we consider the case in which a compact connected Lie group acts isometrically on $(M,g)$ with principal orbits of codimension one.

In the compact case, the classification of four-dimensional cohomogeneity one Einstein metrics is now complete, due to the work of Broder \cite{Broder} and the subsequent work of Donovan \cite{Donovan2}. Recently, the authors \cite{DengWangRigidity} proved that every cohomogeneity one shrinking gradient Ricci soliton on $S^4$ or $S^2\times S^2$ is isometric to the round metric or the product of round metrics, respectively. In view of the classification of simply connected compact
four-dimensional cohomogeneity one manifolds, it remains to consider shrinking gradient Ricci solitons on $\mathbb{CP}^2$
and $\mathbb{CP}^2\#\overline{\mathbb{CP}}{}^2$. Our first result solves these cases and  complete the classification of simply connected compact four dimensional cohomogeneity one shrinking gradient Ricci solitons.

\begin{theo}\label{thm:compact}
Let $(M^4,g,f)$ be a connected, simply connected, compact shrinking gradient Ricci soliton satisfying \eqref{eq:soliton}. Suppose that a compact Lie group acts effectively and isometrically on $(M,g)$ with cohomogeneity one. Then, up to scaling and isometry, $(M,g)$ is one of the following:
\begin{enumerate}
\item the round metric on $S^4$;
\item the product of round metrics of equal radius on $S^2\times S^2$;
\item the Fubini--Study metric on $\mathbb{CP}^2$;
\item the Page Einstein metric on $\mathbb{CP}^2\#\overline{\mathbb{CP}}{}^2$;
\item the Koiso--Cao shrinking gradient K\"ahler--Ricci soliton on $\mathbb{CP}^2\#\overline{\mathbb{CP}}{}^2$.
\end{enumerate}
 In particular, $(M^4,g)$ is Einstein or K\"alher.
\end{theo}

In the noncompact case, Chow, Kotschwar and Munteanu \cite[Open Problem 4.2]{CKM} posed the classification problem for four-dimensional asymptotically conical cohomogeneity one shrinkers. Dung, Ribeiro and Tran \cite[Theorem B and Remark 3]{DRT} classified complete noncompact shrinkers with a cohomogeneity one action by a compact connected Lie group with Lie algebra $\mathfrak u(2)$. We remove both the prescribed $\mathfrak u(2)$ symmetry and
the assumption of conical asymptoticity, and obtain a complete classification of four-dimensional complete noncompact cohomogeneity one shrinking gradient Ricci solitons.

\begin{theo}\label{thm:noncompact}
Let $(M^4,g,f)$ be a complete noncompat shrinking gradient Ricci soliton admitting an isometric cohomogeneity one action by a compact connected Lie group. Then, up to scaling, its universal Riemannian cover is isometric to one of
\begin{equation}\label{eq:models}
 \mathbb{R}^4,\qquad S^3\times\mathbb{R},\qquad S^2\times\mathbb{R}^2,\qquad (\mathcal O(-1),g_{\mathrm{FIK}}),
\end{equation}
where the cylinders have the standard round product metrics and $(\mathcal O(-1),g_{\mathrm{FIK}})$ is the FIK shrinker constructed by Feldman--Ilmanen--Knopf on the total space of $\mathcal O(-1)\to\mathbb{CP}^1$~\cite{FIK}. Moreover, the Gaussian and the Feldman--Ilmanen--Knopf models admit no nontrivial smooth quotients carrying a gradient shrinking soliton structure.
\end{theo}

As an application of our classification in the noncompact case, we establish a rigidity result about four-dimensional asymptotically conical shrinking gradient Ricci solitons. Let $(\Sigma^{n-1},g_{\Sigma})$ be a closed connected Riemannian manifold. Recall that an end $E$ of a Riemannian manifold $(M^n,g)$ is asymptotically conical with link $(\S,g_{\Sigma})$ if there exist a constant $R_0>0$ and a diffeomorphism $\Phi:(R_0,\infty)\times\Sigma\to E$ such that
\begin{equation}\label{eq:AC}
 t^{-2}\rho_t^*\Phi^*g\longrightarrow dr^2+r^2g_\Sigma
 \quad\text{in } C^\infty_{\mathrm{loc}}((0,\infty)\times\Sigma)
\end{equation}
as $t\to\infty$, where $\rho_t(r,\theta)=(tr,\theta)$. If the isometry group $\mathrm{Isom}(\Sigma,g_\Sigma)$ acts on $(\Sigma,g_\Sigma)$ transitively, then we say the link $(\Sigma,g_\Sigma)$ is homogeneous. Our next result gives a complete classification of four-dimensional shrinking gradient Ricci solitons with homogeneous asymptotic links.

\begin{theo}\label{thm:AC}
Let $(M^4,g,f)$ be a complete shrinking gradient Ricci soliton. Suppose that at least one end of $(M,g)$ is asymptotically conical with a homogeneous link. Then $(M,g)$ is isometric to the Gaussian shrinker on $\mathbb{R}^4$ or the FIK shrinker on $\mathcal O(-1)$ up to scaling.
\end{theo}

The paper is organized as follows. In Section~2, we establish the preliminary results and recall the relevant smoothness conditions of cohomogeneity one shrinking soliton metrics on $\mathbb{CP}^2$ and $\mathbb{CP}^2\#\overline{\mathbb{CP}}{}^2$. For distinct collapsing directions at the two endpoints, we rule out non-Einstein compact shrinkers in Section~3. For other collapsing cases, we show that the metric must be biaxial and such a shrinker must be K\"ahler in Section~4. In Section~5 and Section~6, we complete the proof of Theorem~\ref{thm:compact} and Theorems~\ref{thm:noncompact}, \ref{thm:AC} respectively.
Appendix~A contains an algebraic comparison
used in Section~4.

\medskip
\noindent\textbf{Declaration of AI use.}
After completing the classification of cohomogeneity one
shrinking gradient Ricci solitons on $S^4$ and $S^2\times S^2$
in \cite{DengWangRigidity}, the authors consulted ChatGPT, which suggested us to verify $bb^{\prime}=\pm a$ for dealing with the non-Einstein cases. The proofs of R2, R6 and the noncompact case were developed by the authors.   The authors take full responsibility for the correctness of the mathematical content of this paper.

\section{Preliminaries}

In this section, we recall some basic facts about cohomogeneity one shrinking gradient Ricci solitons and establish several preliminary results for the classification in the subsequent sections.

We start with the following lemma, which allows us to work on simply connected manifolds with invariant soliton potentials.

\begin{lem}\label{lem:lift}
Let $(M^n,g,f)$ be a complete shrinking gradient Ricci soliton and $G$ be a compact connected Lie group acting isometrically with cohomogeneity one. Then the universal Riemannian covering $\pi:(N,\widetilde g)\to(M,g)$ is finite and $(N,\widetilde g,f\circ\pi)$ is also a complete shrinking gradient Ricci soliton admitting an effective isometric cohomogeneity one action by a compact connected Lie group. 

Moreover, we can choose a soliton potential invariant under the corresponding compact group on both $M$ and $N$. If $M$ is compact, then every soliton potential is invariant under its isometry group.
\end{lem}

\begin{proof}
By Wylie \cite[Theorem 1.1]{Wylie}, $|\pi_1(M)|<\infty$. Since $\pi$ is a local isometry,
\[
 \Ric_{\widetilde g}+\nabla^2_{\widetilde g}(f\circ\pi)=\pi^*(\Ric_g+\nabla^2_g f)=\lambda\widetilde g.
\]
After quotienting by the ineffective kernel, we may assume that $G$ is compact, connected and acts effectively on $(M,g)$ with cohomogeneity one. Since $\pi:(N,\widetilde g)\to(M,g)$ is a finite regular
Riemannian covering, by \cite[Lemma 5.4]{DengWangSteady}, there exists a compact connected Lie group $\widetilde G$
acting isometrically and effectively on $(N,\widetilde g)$ with cohomogeneity one.

Since both $G$ and $\widetilde G$ are compact, by \cite[Lemma 2.1]{DengWangRigidity}, we can choose a $G$-invariant soliton potential on $(M,g)$ and a $\widetilde G$-invariant soliton potential on $(N,\widetilde g)$. If the manifold is compact, then $\nabla^2(f\circ\gamma-f)=0$ for every $\gamma\in G$. This shows that $f\circ\gamma-f$ is a harmonic function, which forces that
\begin{align*}
    f\circ \gamma-f=C\qquad\text{on}~M
\end{align*}
for some constant $C$ by the compactness of $M$. Since $\gamma$ is an isometry,
\begin{align*}
    \int_M f\circ \gamma \,dV_g=\int_M f\, dV_g.
\end{align*}
This implies that $C=0$. Hence, $f\circ \gamma=f$ for each $\gamma\in G$ and $f$ is invariant under $G$.
\end{proof}

By Lemma \ref{lem:lift}, we choose an invariant potential in the remaining part of this section. Now we recall some preliminaries about cohomogeneity one metrics. Let $G$ be a compact connected Lie group acting on a connected manifold $M$ with cohomogeneity one. By Mostert's classification \cite{Mostert}, the orbit space $M/G$ is one of the four types
listed in Table~\ref{tab:orbit-space}, where $H$ denotes the principal isotropy subgroup and $K$ or $K_\pm$ denote the isotropy subgroups at the endpoints.

\begin{table}[ht]
\centering
\begin{tabular}{ccc}
\hline
Orbit space $M/G$ & Compactness of $M$ & Fundamental group $\pi_1(M)$ \\
\hline
$\mathbb R$ & Noncompact & $\pi_1(G/H)$ \\
$[0,\infty)$ & Noncompact & $\pi_1(G/K)$ \\
$S^1$ & Compact & Surjects onto $\mathbb Z$ \\
$[0,T]$ & Compact &
$\pi_1(G/K_-)*_{\pi_1(G/H)}\pi_1(G/K_+)$ \\
\hline
\end{tabular}
\caption{Orbit spaces of cohomogeneity one manifolds.}
\label{tab:orbit-space}
\end{table}

In the circle case, $M$ is a fiber bundle over $S^1$ with
connected fiber $G/H$. The homotopy exact sequence yields a
surjective homomorphism
\[
    \pi_1(M)\longrightarrow \pi_1(S^1)\simeq\mathbb Z.
\]
Since a complete shrinking gradient Ricci soliton has finite
fundamental group by Wylie's theorem \cite{Wylie}, the circle
case cannot occur. Consequently, the orbit space is a closed
interval in the compact case, and either a line or a closed half-line in the noncompact case. On the regular part, we can write
\begin{equation}\label{eq:generalmetric}
 g=d s^2+g_s,\qquad f=f(s),\qquad s\in I,
\end{equation}
where $I$ is the interior of the orbit space. Let
\begin{equation}\label{eq:notations}
 L_s=\tfrac12 g_s^{-1}g_s',\quad H=\tr L_s,\quad \cS=\tr(L_s^2),\quad h=f',\quad \xi=H-h,
 \quad \mu=J e^{-f},
\end{equation}
where $J$ is the volume density of the principal orbit, normalized by a constant independent of $s$. By \cite[Corollary 3.2]{DengWangRigidity}, we have
\begin{equation}\label{eq:logmu}
    (\log J)'=H,\qquad (\log\mu)'=\xi.
\end{equation}

As in our previous work \cite[Section 3]{DengWangRigidity}, the derivative of the soliton potential satisfies a linear
second-order differential equation, which plays an important role in the classification. We record this equation together with several useful identities in the following lemma.

\begin{lem}\label{lem:potential}
Let $(M^n,g,f)$ be a cohomogeneity one shrinking gradient Ricci soliton with $(g,f)$ of the form \eqref{eq:generalmetric}. Then
\begin{align}
 \xi'&=-\lambda-\cS,\label{eq:xi}\\
 \cL h&=0,\label{eq:Lh}\\
 -(\mu h')'+\cS\mu h&=\lambda\mu h\label{eq:weightedh}
\end{align}
on $I$, where $\cL$ is an operator defined by
\begin{align*}
    \cL v=v''+\xi v'+(\lambda-\cS)v,\qquad \forall\, v\in C^\infty(I).
\end{align*}
Moreover, for every positive smooth function $P$ on $I$, writing $u=h/P$ and $\Theta=\cL P/P$, we have
\begin{equation}\label{eq:flux}
 (\mu P^2u')'=-\Theta\mu P^2u=-\Theta\mu Ph.
\end{equation}
\end{lem}

\begin{proof}
By the radial Ricci curvature formula
\cite[Equation (1.2)]{DancerWang} and the radial component
of \eqref{eq:soliton}, we have
\[
    \Ric(\partial_s,\partial_s)=-H'-\cS,
    \qquad -H'-\cS+h'=\lambda,
\]
which gives \eqref{eq:xi}. Since the metric $g$ has the form \eqref{eq:generalmetric},
\begin{align}\label{eq:Delf-radial}
    \Delta_f f=h'+\xi h.
\end{align}
Then we can use \eqref{eq:Delf-radial} and the standard soliton identities
(cf.~\cite[Lemma 2.2]{DengWangRigidity})
\begin{equation}\label{eq:solitonids}
    R+\Delta f=n\lambda,\qquad
    R+|\nabla f|^2-2\lambda f=C_0
\end{equation}
to obtain
\[
    h'+\xi h=n\lambda-C_0-2\lambda f.
\]
Differentiating this identity and using \eqref{eq:xi} yields
\[
    h''+\xi h'+(\xi'+2\lambda)h
    =h''+\xi h'+(\lambda-\cS)h=0,
\]
which is exactly equation \eqref{eq:Lh}. By \eqref{eq:logmu}, we obtain the equivalent divergence
form \eqref{eq:weightedh}
(cf.~\cite[Corollary 3.2]{DengWangRigidity}).

For any positive smooth function $P$ on $I$, writing
$h=Pu$ and using \eqref{eq:Lh}, we have
\begin{align}\label{eq:L-Pu}
    0=\cL(Pu)
    =P\left(u''+
    \left(2\frac{P'}{P}+\xi\right)u'
    +\Theta u\right).
\end{align}
Then \eqref{eq:flux} follows from combining \eqref{eq:logmu} and \eqref{eq:L-Pu}.
\end{proof}

The following comparison lemma is also a generalization of \cite[Lemma 3.3]{DengWangRigidity}.

\begin{lem}\label{lem:comparison}
Let the hypotheses of Lemma \ref{lem:potential} hold with $I=(0,T)$ and $T<\infty$. Suppose $P>0$ on $I$, $u=h/P$ extends smoothly to $[0,T]$, and
\begin{align}\label{eq:boundary-muP}
    \lim_{s\to 0^+}(\mu P^2)(s)
    =\lim_{s\to T^-}(\mu P^2)(s)=0.
\end{align}
 If $\Theta=\cL P/P$ and the integrals below exist, then
\begin{equation}\label{eq:comparison}
 \int_0^T\mu P^2\big((u')^2-\Theta u^2\big)d s=0.
\end{equation}
In particular, $\Theta<0$ on $(0,T)$ implies that  $h\equiv0$.
\end{lem}

\begin{proof}
Multiplication of \eqref{eq:flux} by $u$ and integration over $[\varepsilon,T-\varepsilon]$ gives
\[
 \int_{\varepsilon}^{T-\varepsilon}\mu P^2\big((u')^2-\Theta u^2\big)d s
 =\big[\mu P^2uu'\big]_{\varepsilon}^{T-\varepsilon}.
\]
Then \eqref{eq:comparison} follows from \eqref{eq:boundary-muP} and letting $\varepsilon\to 0^+$.
\end{proof}

We also recall the following regular-singular uniqueness lemma from \cite[Lemma 3.5]{DengWangRigidity}.
\begin{lem}\label{lem:rs}
Let $k\geq1$, $m\geq1$ be integers and $\varepsilon$ be a positive number. Suppose $y(r)$ and $v(r):=y(r)/r^m$ are both smooth functions on $[0,\varepsilon)$. Moreover, $y$ satisfies
\begin{equation}\label{eq:rs}
 y''+\big(k/r+p(r)\big)y'-\big(m(m+k-1)/r^2+q(r)\big)y=0,
\end{equation}
where $p(r)=O(r)$ and $q(r)=O(1)$ as $r\to 0^+$. If $v(0)=0$, then $y\equiv0$ in a neighborhood of $0$.
\end{lem}

\begin{proof}
By \eqref{eq:rs} and the definition of $v$ we can get
\begin{align}\label{eq:second-v}
    v''+\left(\frac{2m+k}{r}+p(r)\right)v'+\left(\frac{mp(r)}r-q(r)\right)v=0.
\end{align}
Let
\begin{align*}
    B=r^{2m+k}\exp\left(\int_0^r p(t)d t\right),\qquad Q=mp/r-q.
\end{align*}
Then as $r\to 0^+$ we have
\begin{align}\label{eq:asy-BQ}
    \frac{B(r)}{r^{2m+k}}\longrightarrow 1,\qquad Q(r)=O(1).
\end{align}
By \eqref{eq:second-v} and the definition of $B$,
\begin{align}\label{eq:Bv}
    (Bv')'=-BQv.
\end{align}
Combining \eqref{eq:Bv} with \eqref{eq:asy-BQ} and $v(0)=0$, we obtain
\begin{align*}
 |v'(r)|&\leq B(r)^{-1}\int_0^r B(t)|Q(t)v(t)|d t
 \leq Cr\sup_{[0,r]}|v|,\\
 \sup_{[0,r]}|v|&\leq Cr^2\sup_{[0,r]}|v|,
\end{align*}
where $C$ is a constant. This implies that $v\equiv0$ on $[0,r]$ for $Cr^2<1$.
\end{proof}

\begin{lem}\label{lem:sign}
Let $(M^n,g,f)$ be a compact connected cohomogeneity one shrinking gradient Ricci soliton with invariant potential and orbit space $[0,T]$. Suppose the two endpoints are singular orbits of codimension at least two. Then either $h\equiv0$, or $h>0$ on $(0,T)$, or $h<0$ on $(0,T)$. If $h\not\equiv0$, then $h^\pr\not= 0$ at both endpoints.
\end{lem}

\begin{proof}
The proof is almost the same with \cite[Lemma~3.4]{DengWangRigidity}. For the reader's convenience, we sketch the proof here.

By the smoothness conditions,
\begin{align}\label{eq:boundary-h}
    h(0)=h(T)=0
\end{align}
and near a singular orbit of codimension $k+1$,
\begin{equation}\label{eq:generalend}
 \mu\asymp r^k,\quad \partial_r\log\mu=k/r+O(r),\quad \cS=k/r^2+O(1),\quad h=O(r),\quad h'=O(1),
\end{equation}
where $r$ is the distance coordinate with respect to a singular orbit. Let $\Lambda_1$ be the first positive eigenvalue of $-\Delta_f$. Then by \cite[Corollary~1]{ChZ} and the variational characterization of $\L_1$ in \cite[Section~2]{ChZ}, we have $\L_1>\lambda$ and
\begin{align}\label{eq:chara-Lambda}
    \int_M|\na u|^2 e^{-f}dV_g\geq \L_1 \int_M u^2 e^{-f} dV_g
\end{align}
for every $u$ satisfying
\begin{align*}
    u\in W^{1,2}(M,e^{-f}dV_g),\quad u\not\equiv0,\quad \int_M u e^{-f} dV_g=0.
\end{align*}
If $h$ changes sign, let $h_+=\max(h,0)$, $h_-=\max(-h,0)$ and
\[
 c=\frac{\int_0^T h_+\mu \,d s}{\int_0^T h_-\mu \,d s},\qquad v=h_+-ch_-.
\]
By \eqref{eq:generalend}, $v$ defines a nonzero radial Lipschitz function on $M$ with
\begin{align*}
    \int_0^T v(s) \mu(s)\, ds=0.
\end{align*}
Multiplying \eqref{eq:weightedh} with $h_{\pm}$ while using  \eqref{eq:boundary-h} and \eqref{eq:generalend}, we obtain 
\begin{align}\label{eq:test-h-equation}
    \int_0^T\mu\big((h_\pm')^2+\cS h_\pm^2\big)d s
 =\lambda\int_0^T\mu h_\pm^2d s.
\end{align}
Let $\pi_I:M\to[0,T]$ denote the orbit projection. Since the singular
orbits have zero volume, integration over the principal orbits gives
\begin{align*}
        (\pi_I)_*(\mathrm{e}^{-f}dV_g)=C\mu(s)\,ds,\qquad
    \int_M|\nabla v|^2\mathrm{e}^{-f}dV_g
    =C\int_0^T(v')^2\mu\,ds,
\end{align*}
where $C>0$ depends only on the normalization of $J$. 
Since $h_+'h_-'=0$ almost everywhere and $\cS\geq0$,
\eqref{eq:test-h-equation} gives
\[
 \Lambda_1\int_0^T\mu v^2d s\leq\int_0^T\mu(v')^2d s
 =\int_0^T\mu\big((h_+')^2+c^2(h_-')^2\big)d s
 \leq\lambda\int_0^T\mu v^2d s,
\]
which contradicts $\Lambda_1>\lambda$. This shows that $h$ does not change sign on $(0,T)$. By the uniqueness of the ODE \eqref{eq:Lh}, a zero of $h$ in $(0,T)$ forces that $h\equiv0$. Hence, if $h\not\equiv 0$, then either $h>0$ on $(0,T)$ or $h<0$ on $(0,T)$.

Finally, at a singular orbit, \eqref{eq:Lh} has the form \eqref{eq:rs} with $m=1$ and $k$ as in \eqref{eq:generalend}. By the boundary conditions \eqref{eq:boundary-h}, $w;=h/r$ extends smoothly to $r=0$. If $w(0)=0$, then Lemma \ref{lem:rs} and interior uniqueness of the ODE \eqref{eq:Lh} would give $h\equiv0$. Therefore, $h^\pr\not=0$ at $0$ and $T$ if $h\not\equiv 0$.
\end{proof}

For the reduced $\mathrm{SU}(2)$ actions used below, the diagonalization result of Donovan \cite[Theorem 3.1]{Donovan} allows us to write the metric on the local homogeneous cover as
\begin{equation}\label{eq:diag}
 g=d s^2+\sum_{i=1}^3 a_i(s)^2\sigma_i^2,\qquad a_i>0,
\end{equation}
where $\sigma_i$ are dual to a fixed left-invariant frame $X_i$ on $\mathrm{SU}(2)$ with $[X_i,X_j]=2X_k$ for cyclic indices. Let
\begin{equation}\label{eq:diagonalvars}
 \ell_i=\frac{a_i'}{a_i},\qquad R_i=\frac{a_i}{a_ja_k},\qquad x_i=a_i^2,\qquad J=a_1a_2a_3,
\end{equation}
where $i,j,k\in\lbrace 1,2,3 \rbrace$. For the metric \eqref{eq:diag}, we have
\begin{align*}
    H=\sum_i\ell_i,\qquad \cS=\sum_i\ell_i^2.
\end{align*}
By Milnor's formula \cite[Theorem~4.3]{Milnor1976}
(see also \cite{BohmLafuenteSimon2019}),
the intrinsic Ricci eigenvalues of the orbit metric are
\begin{equation}\label{eq:ricorbit}
 r_i=2\big(R_i^2-(R_j-R_k)^2\big)
 =2\frac{x_i^2-(x_j-x_k)^2}{x_1x_2x_3}.
\end{equation}
Note that the symbol $R$ without an index denotes scalar curvature, not one of the $R_i$.

\begin{lem}\label{lem:ratio}
Let $(M,g,f)$ be a cohomogeneity one shrinking gradient Ricci soliton with $g$ of the form \eqref{eq:diag} and invariant potential $f(s)$. Let $L_{ij}=\log(a_i/a_j)$. Then
\begin{align}
 \ell_i'&=r_i-\lambda-\xi\ell_i, \qquad R_i'=(\ell_i-\ell_j-\ell_k)R_i,\label{eq:diagsystem}\\
 (\mu L_{ij}')'&=\mu(r_i-r_j)
 =4\mu(R_i-R_j)(R_i+R_j-R_k)\notag\\
 &=4\mu\frac{(x_i-x_j)(x_i+x_j-x_k)}{x_1x_2x_3}.\label{eq:ratio}
\end{align}
\end{lem}

\begin{proof}
Let $e_i=a_i^{-1}X_i$. By the tangential Ricci curvature
formula \cite[Equation (1.4)]{DancerWang}, we have
\[
    \Ric_g(e_i,e_i)=r_i-\ell_i'-H\ell_i,
    \qquad
    \nabla^2f(e_i,e_i)=h\ell_i.
\]
Then the first equation of \eqref{eq:diagsystem} follows directly from the tangential component of \eqref{eq:soliton}. By the definitions of $R_i,\ell_i$, we can also get the second equation of \eqref{eq:diagsystem}. Since $L_{ij}'=\ell_i-\ell_j$, \eqref{eq:logmu}, \eqref{eq:diagsystem} and \eqref{eq:ricorbit} give us \eqref{eq:ratio}.
\end{proof}

We record the endpoint conditions used below, with $r$ denoting distance to the singular orbit. If the corresponding singular orbit is a fixed point, then for each $i\in \lbrace 1,2,3 \rbrace$, around this orbit we have
\begin{equation}\label{eq:fixedsmooth}
 a_i=r+O(r^3),\qquad \partial_r a_i=1+O(r^2),\qquad h=O(r).
\end{equation}
For a two-dimensional singular orbit, we call it
a bolt. Suppose that $a_1$ collapses at a bolt
of speed $n$ (in the normalization of
\eqref{eq:diag}). The smoothness conditions imply
that $a_1$ admits a smooth odd extension across
$r=0$, with $\partial_r a_1(0)=n$. In particular,
\begin{equation}\label{eq:boltsmooth}
\begin{aligned}
    a_1&=nr+\alpha r^3+O(r^5),\\
    a_2(0)&=a_3(0)=b_0>0,
\end{aligned}
\end{equation}
where $\al$ is a real number. The representation-dependent smoothness conditions \cite[Section 3.1, (8)--(9)]{Donovan} also give the following expansions at the speeds required in the compact proof (the labels may be permuted):
\begin{align}
 n=1:\quad & a_2,a_3=b_0+O(r^2),\qquad \log(a_3/a_2)=r^4 U(r),\quad U\text{ smooth and even};\label{eq:smooth1}\\
 n=2:\quad & a_2=b_0+c_2r^2+O(r^4),\quad a_3=b_0+c_3r^2+O(r^4);\label{eq:smooth2}\\
 n=4:\quad & a_2=b_0+\gamma r+O(r^2),\quad a_3=b_0-\gamma r+O(r^2),\quad a_2(r)=a_3(-r).\label{eq:smooth4}
\end{align}

For the rest of the compact argument we normalize $\lambda=1$ in the soliton equation \eqref{eq:soliton}. 

\begin{lem}
\label{lem:compact-reduction}
Let $(M^4,g)$ be a compact simply connected
cohomogeneity one shrinking gradient Ricci soliton.
Then up to scaling, either $g$ is the round metric on $S^4$ or the product of round metrics on $S^2\times S^2$, or $M$ is diffeomorphic to
$\mathbb{CP}^2$ or $\mathbb{CP}^2\#\overline{\mathbb{CP}}{}^2$.
In the latter two cases, $g$ is invariant under an
almost effective cohomogeneity one $\mathrm{SU}(2)$
action. Moreover, up to reversing the normal geodesic
and simultaneously permuting the orbit directions,
the corresponding boundary conditions are among
those listed in Table~\ref{tab:compact}.

\begin{table}[ht]
\centering\normalfont\small
\begin{tabular}{@{}lllc@{}}
\toprule
Case & Manifold & Endpoint types & Collapsing directions\\
\midrule
$\mathrm{R2}$ & $\mathbb{CP}^2$
& Bolts of speeds $4,2$ & Different\\
$\mathrm{R4}$ & $\mathbb{CP}^2$
& Fixed point, speed-one bolt & All, then one\\
$\mathrm{R5}$ & $\mathbb{CP}^2\#\overline{\mathbb{CP}}{}^2$
& Two bolts of speed $n$ ($n$ odd) & Same\\
$\mathrm{R6}$ & $\mathbb{CP}^2\#\overline{\mathbb{CP}}{}^2$
& Two speed-one bolts & Different\\
\bottomrule
\end{tabular}
\caption{Reduced boundary conditions on the two
projective surfaces.}
\label{tab:compact}
\end{table}

\end{lem}

\begin{rem}
The labels R1--R6 refer to the corresponding rows in
\cite[Table 4]{Donovan}. Cases R1 and R3 correspond
to $S^4$, while the even-$n$ cases in R5 and R6
correspond to $S^2\times S^2$. These cases have already
been settled in \cite[Theorems 1.2 and 1.3]{DengWangRigidity}
and are therefore omitted from Table 2.
\end{rem}

\begin{proof}
By the classification of reduced cohomogeneity one
actions on compact simply connected four-manifolds
\cite[Table~2]{Donovan}, the underlying manifold
is diffeomorphic to one of
\[
 S^4,\qquad S^2\times S^2,\qquad
 \mathbb{CP}^2,\qquad
 \mathbb{CP}^2\#\overline{\mathbb{CP}}{}^2.
\]
The first two cases follow from
\cite[Theorems~1.2 and~1.3]{DengWangRigidity}.

On $\mathbb{CP}^2$ and $\mathbb{CP}^2\#\overline{\mathbb{CP}}{}^2$, the effective irreducible acting group is either $\mathrm{SU}(2)$
or $\mathrm{SO}(3)$ by \cite[Table~2]{Donovan}.
Passing to the double cover in the latter case
\cite[Remark~2.11]{Donovan}, we may assume that
the acting group is $\mathrm{SU}(2)$.

By the diagonalization theorem
\cite[Theorem~3.1]{Donovan} and the classification
of the corresponding smoothness conditions
\cite[Table~4]{Donovan}, the possible endpoint
configurations are precisely $\mathrm{R2}$,
$\mathrm{R4}$, $\mathrm{R5}$ and $\mathrm{R6}$
in Table~\ref{tab:compact}. 
\end{proof}

We now analyze the reduced boundary conditions
in Table~\ref{tab:compact}.

\begin{lem}\label{lem:compactorder}
Let $(M^4,g,f)$ be a simply connected compact cohomogeneity one shrinking gradient Ricci soliton on $\mathbb{CP}^2$ or $\mathbb{CP}^2\#\overline{\mathbb{CP}}{}^2$ with diagonal metric \eqref{eq:diag} and one of the boundary conditions in Table \ref{tab:compact}. Then the following assertions hold.
\begin{enumerate}
\item In $\mathrm{R4}$ and $\mathrm{R5}$, let $a_1$ be the coefficient that collapses at the bolt or at both bolts. Then $0<a_1<a_2=a_3$ on $(0,T)$.
\item In $\mathrm{R2}$ and $\mathrm{R6}$, let $a_1$ and $a_2$ collapse at the left and right endpoints, respectively. Then $a_3>\max(a_1,a_2)$ and $\ell_1>\ell_3>\ell_2$ on $(0,T)$.
\end{enumerate}
\end{lem}

\begin{proof}
For the first case, consider the four ratios $a_1/a_2,a_1/a_3,a_2/a_3,a_3/a_2$. By the boundary conditions \eqref{eq:fixedsmooth} and \eqref{eq:boltsmooth}, all their endpoint limits are at most one. If
\begin{align}\label{eq:M-ratio}
    M:=\max_{s\in [0,T]}\left\lbrace \frac{a_1}{a_2},\frac{a_1}{a_3},\frac{a_2}{a_3},\frac{a_3}{a_2} \right\rbrace>1,
\end{align}
then there exists a ratio $a_i/a_j$ such that
\begin{align*}
    \frac{a_i}{a_j}(s_*)=M>1
\end{align*}
for some $s_*\in (0,T)$. This implies that
\begin{align*}
    a_i(s_*)\geq a_k(s_*),\qquad \lbrace i,j,k \rbrace=\lbrace 1,2,3 \rbrace. 
\end{align*}
By the definition of $L_{ij}$ in Lemma~\ref{lem:ratio}, $s_*$ is a maxima of $L_{ij}$. Hence,
\begin{align*}
    L_{ij}'(s_*)=0,\qquad L_{ij}''(s_*)\leq 0.
\end{align*}
On the other hand, \eqref{eq:ratio} implies that
\[
 \mu L_{ij}''=4\mu\frac{(x_i-x_j)(x_i+x_j-x_k)}{x_1x_2x_3}>0.
\]
This contradiction shows that $M\leq 1$ and thus $a_1\leq a_2=a_3$. By the uniqueness of the equation \eqref{eq:ratio}, if the ratio $a_1/a_2$ or $a_1/a_3$ attains 1 at some point in $(0,T)$, then we would have $a_1\equiv a_2$ or $a_1\equiv a_3$. This contradicts the boundary conditions \eqref{eq:boltsmooth}. 

In the second case the same argument with $a_1/a_3,a_2/a_3$ gives $a_1,a_2< a_3$. This implies that $r_i-r_3<0$ for $i=1,2$. At the endpoint where $a_i$ does not collapse, $L_{i3}'=O(1)$ and $\mu=O(r)$, hence $\mu L_{i3}^{\pr}=0$ at this endpoint. Note that $L_{ij}^\pr=\ell_i-\ell_j$, we can integrate  \eqref{eq:ratio} to get
\[
 \mu(\ell_1-\ell_3)(s)=-\int_s^T\mu(r_1-r_3)d t>0,\qquad
 \mu(\ell_2-\ell_3)(s)=\int_0^s\mu(r_2-r_3)d t<0.
\]
This shows that $\ell_1>\ell_3>\ell_2$ on $(0,T)$ in this case.
\end{proof}

\section{Compact solutions with different collapsing directions}

Throughout this section, $(M^4,g,f)$ is a shrinking gradient Ricci soliton satisfying the compact hypotheses in Table~\ref{tab:compact} with case $\mathrm{R2}$ or $\mathrm{R6}$ and the normalization $\lambda=1$ in \eqref{eq:soliton}.
By Lemmas~\ref{lem:lift} and \ref{lem:compact-reduction}, the potential function $f$ is invariant and the metric $g$ takes the form \eqref{eq:diag} on $(0,T)$.

Let $h,H,\cS,\xi,\mu$ be defined as in \eqref{eq:notations},
and let $\ell_i,R_i,x_i$ be defined as in
\eqref{eq:diagonalvars}. By \eqref{eq:xi} and
\eqref{eq:diagsystem}, the soliton equations take the form
\begin{align}
    h'&=1+\sum_{i=1}^3(\ell_i'+\ell_i^2),
    \label{eq:diff-radial}\\
    \ell_i'&=r_i-1-\xi\ell_i,\qquad i=1,2,3,
    \label{eq:diff-tangential}
\end{align}
where $r_i$ is defined as in \eqref{eq:ricorbit}. Equivalently, the radial equation
\eqref{eq:diff-radial} can be written as
\[
    \xi'=-1-\cS.
\]
We label the orbit directions so that $a_1$ and $a_2$
collapse at $s=0$ and $s=T$ respectively. Let $n_-$ and $n_+$ denote the corresponding collapsing
speeds. By Table~\ref{tab:compact}, we have
\[
    (n_-,n_+)=
    \begin{cases}
        (4,2)\text{ or }(2,4), & \mathrm{R2},\\
        (1,1), & \mathrm{R6}.
    \end{cases}
\]
 By \eqref{eq:boltsmooth},
at the two singular orbits we have
\begin{align}
    a_1(s)&=n_-s+O(s^3)\qquad\text{as}~s\to 0,\notag\\
    a_2(0)&=a_3(0)>0,
    \label{eq:diff-left-smooth}\\
    a_2(s)&=n_+(T-s)+O((T-s)^3)\qquad\text{as}~s\to T,\notag\\
    a_1(T)&=a_3(T)>0.
    \label{eq:diff-right-smooth}
\end{align}
Moreover, the smoothness of the invariant potential gives
\begin{equation}\label{eq:potential-boundary}
    h(0)=h(T)=0.
\end{equation}
In cases the collapsing speeds of $1,2,4$, \eqref{eq:smooth1}--\eqref{eq:smooth4} give us more precise expansions For more precise expansions. At either bolt, \eqref{eq:generalend} with $k=1$ gives 
\begin{equation}\label{eq:diff-end-asymptotics}
\begin{aligned}
    \mu&\asymp r,\qquad
    \partial_r\log\mu=\frac1r+O(r),\\
    \cS&=\frac1{r^2}+O(1),\\
    h&=O(r),\qquad h'=O(1).
\end{aligned}
\end{equation}

In this section, we will prove that $(M^4,g,f)$ must
be Einstein. We begin by introducing a change of
variables and deriving a system of equations common
to both cases.

\subsection{The comparison system and its basic properties}

\begin{lem}\label{lem:diffvars}
Let
\begin{equation}\label{eq:diffvars}
 \begin{gathered}
 P=\frac{a_1a_2}{a_3},\quad
 d\tau=\frac{ds}{P},\quad
 S=\frac{a_1^2}{a_3^2},\quad
 T_1=\frac{a_2^2}{a_3^2},\\
 x=1-S,\qquad y=1-T_1
 \end{gathered}
\end{equation}
and
\begin{equation}\label{eq:pqvars}
 p=P(\ell_1-\ell_3),\quad
 q=P(\ell_3-\ell_2),\quad
 K=\frac{Ph}{2},\quad V=K-P\ell_3,
\end{equation}
where $\ell_i$ is the quantity defined in \eqref{eq:diagonalvars}. Then $\tau$ ranges over $\mathbb{R}$ and
\begin{align}\label{eq:S-T1-xypq-ineq}
     0<S,T_1<1,\qquad x,y,p,q>0.
\end{align}
Moreover, if $n_-$ and $n_+$ denote the collapsing
speeds at the left and right endpoints respectively,
then
\begin{equation}\label{eq:difflimits}
 \begin{aligned}
 \lim_{\tau\to-\infty}(S,T_1,p,q,V)
   &=(0,1,n_-,0,0),\\
 \lim_{\tau\to+\infty}(S,T_1,p,q,V)
   &=(1,0,0,n_+,0).
 \end{aligned}
\end{equation}
\end{lem}

\begin{proof}
By Lemma~\ref{lem:compactorder}(2), we have
\[
 a_1,a_2<a_3,\qquad \ell_1>\ell_3>\ell_2
\]
on the principal orbit interval. This immediately
gives the inequalities in \eqref{eq:S-T1-xypq-ineq}.

 By the endpoint smoothness conditions \eqref{eq:diff-left-smooth}--\eqref{eq:diff-right-smooth},
 $P\sim n_\pm r$ at the respective endpoints. Since $d\tau=ds/P$, we can get that
$\tau\to-\infty$ at the left endpoint and
$\tau\to+\infty$ at the right endpoint. Then the limits in \eqref{eq:difflimits} follow directly
from the definitions of $S,T_1,p,q,V$ and the boundary conditions \eqref{eq:diff-left-smooth}--\eqref{eq:potential-boundary}.
\end{proof}

\begin{lem}\label{lem:diffsystem}
Let $C=S+T_1-1=S-y=T_1-x$. Then the variables in \eqref{eq:diffvars}--\eqref{eq:pqvars} satisfy
\begin{align}
 \dot S&=2Sp,& \dot T_1&=-2T_1q,\label{eq:ST}\\
 \dot p&=2Vp-4x(S+y),& \dot q&=2Vq+4y(T_1+x),\label{eq:pq}\\
 \dot V&=K^2-V^2+2V(p-q)+pq+C^2-4xy,\label{eq:Vdiff}
\end{align}
where a dot denotes differentiation with respect to $\tau$. Moreover, if we define
\begin{equation}\label{eq:GWE}
 G=V-C,\qquad W=2y-q,
\end{equation}
then 
\begin{align}
 \dot G&=K^2-G^2+2(p-q-C)G-(p+2x)W,\label{eq:G}\\
 \dot W&=(2V-4T_1)W-4yG.\label{eq:W}
\end{align}
\end{lem}

\begin{proof}
Since $d/d\tau=P\,d/ds$, differentiating the ratios in
\eqref{eq:diffvars} gives \eqref{eq:ST}. Moreover, by \eqref{eq:pqvars},
\begin{align*}
    P'&=P\ell_3+p-q,\\
    P\xi&=3P\ell_3+p-q-2K,\\
    (R_1,R_2,R_3)&=P^{-1}(S,T_1,1).
\end{align*}
In particular,
\[
    P'-P\xi=2V.
\]
By the tangential soliton equations
\eqref{eq:diff-tangential}, we obtain
\begin{equation}\label{eq:dot-pq-proof}
    \begin{aligned}
        \dot p&=(P'-P\xi)p+P^2(r_1-r_3),\\
        \dot q&=(P'-P\xi)q+P^2(r_3-r_2).
    \end{aligned}
\end{equation}
On the other hand, by \eqref{eq:ricorbit},
\begin{equation}\label{eq:P-square-r-iden}
    \begin{aligned}
        P^2(r_1-r_3)&=-4x(S+y),\\
    P^2(r_3-r_2)&=4y(T_1+x).
    \end{aligned}
\end{equation}
Then \eqref{eq:pq} follows from substituting \eqref{eq:P-square-r-iden} into \eqref{eq:dot-pq-proof}.

For the evolution equation for $V$, combining \eqref{eq:diff-radial} and
\eqref{eq:diff-tangential} we obtain
\begin{align*}
    \frac{h'}2-\ell_3'
    &=\frac12\big(
        \ell_1'+\ell_2'-\ell_3'+\cS+1
      \big)\\
    &=\frac{r_1+r_2-r_3}{2}
      +\frac{\cS-\xi(\ell_1+\ell_2-\ell_3)}{2}\\
    &=\frac{r_1+r_2-r_3}{2}
      -\ell_1\ell_2+\ell_3^2
      +\frac{h}{2}\frac{P'}{P},
\end{align*}
where we have used $P'/P=\ell_1+\ell_2-\ell_3$ and $\xi=H-h$ in the last equality. By \eqref{eq:ricorbit}, we also have
\[
    P^2(r_1+r_2-r_3)=2C^2-8xy.
\]
Since $V=P(h/2-\ell_3)$, it follows that
\begin{align*}
    \dot V
    &=P'V+P^2\left(\frac{h'}2-\ell_3'\right)\\
    &=(V+K)P'-P^2\ell_1\ell_2
      +P^2\ell_3^2+C^2-4xy\\
    &=(V+K)(K-V+p-q)
      -(K-V)(p-q)+pq+C^2-4xy\\
    &=K^2-V^2+2V(p-q)+pq+C^2-4xy,
\end{align*}
where we used $P\ell_3=K-V$. This proves \eqref{eq:Vdiff}.

Finally, by \eqref{eq:ST}, we have
\[
    \dot C=2Sp-2T_1q,\qquad
    \dot y=2T_1q.
\]
Using \eqref{eq:Vdiff} and $V=G+C$, we obtain
\begin{align*}
    \dot G
    &=\dot V-\dot C\\
    &=K^2-G^2+2(p-q-C)G\\
    &\quad+2(C-S)p+2(T_1-C)q+pq-4xy\\
    &=K^2-G^2+2(p-q-C)G\\
    &\quad-2py+2xq+pq-4xy\\
    &=K^2-G^2+2(p-q-C)G
      -(p+2x)(2y-q).
\end{align*}
Similarly, \eqref{eq:pq} gives 
\begin{align*}
    \dot W
    &=2\dot y-\dot q\\
    &=(4T_1-2V)q-4y(T_1+x)\\
    &=(2V-4T_1)(2y-q)-4y(V-C),
\end{align*}
where we have used $C-S=-y$ and $T_1-C=x$.
The definitions of $G$ and $W$ in \eqref{eq:GWE} now give
\eqref{eq:G} and \eqref{eq:W}.
\end{proof}

\begin{lem}\label{lem:Gneg}
Under the hypotheses of Lemma \ref{lem:diffsystem}, at every finite $\tau$,
\[
 G(\tau)<0\quad\Longrightarrow\quad W(\tau)>0.
\]
\end{lem}
\begin{proof}
Fix $\tau$ with $G(\tau)<0$ and let $(\alpha,\beta)$ be the component of $\{G<0\}$ containing $\tau$. For
$\alpha<\tau_0<\tau$, integration of \eqref{eq:W} gives
\begin{equation}\label{eq:integral-factor}
\begin{aligned}
 W(\tau)={}&
 \exp\left(\int_{\tau_0}^{\tau}(2V-4T_1)\,dt\right)W(\tau_0)\\
 &-4\int_{\tau_0}^{\tau}
 \exp\left(\int_v^\tau (2V-4T_1)\,dt\right)y(v)G(v)\,dv.
\end{aligned}
\end{equation}
Since $y>0$ and $G<0$ on $(\alpha,\tau]$,
\begin{align*}
    -4\int_{\tau_0}^{\tau}
 \exp\left(\int_v^\tau (2V-4T_1)\,dt\right)y(v)G(v)\,dv>0.
\end{align*}

If $\alpha$ is finite, then $G(\alpha)=0$ and $\dot G(\alpha)\leq0$.
By \eqref{eq:G}, $(p+2x)W\geq K^2$ at $\alpha$.  Hence, $W(\alpha)\geq0$.
If $\alpha=-\infty$, then $2V-4T_1\to-4$ and $W\to0$ by
\eqref{eq:difflimits}. This implies that
\begin{align*}
    \exp\left(\int_{\tau_0}^{\tau}(2V-4T_1)\,dt\right)W(\tau_0)\longrightarrow 0
\end{align*}
as $\tau_0\to-\infty$. In either case, letting
$\tau_0\to\alpha$ in \eqref{eq:integral-factor} gives $W(\tau)>0$.
\end{proof}

\subsection{Two distinct speed-one bolts}

In this subsection, we consider the case $\mathrm{R6}$ in Table~\ref{tab:compact},
where the two collapsing directions are distinct
and both collapsing speeds are equal to one.
We will show that no smooth compact shrinking gradient
Ricci soliton exists with these boundary conditions.

We begin by using the comparison equations established
above and the smoothness conditions at the two bolts
to obtain bounds for $p$ and $q$ and determine the
endpoint limits of the normalized variables $d$ and $e$.

\begin{lem}\label{lem:speed1bounds}
Let $(M^4,g,f)$ be a compact simply connected
cohomogeneity one shrinking gradient Ricci soliton
with $\lambda=1$ and diagonal metric \eqref{eq:diag}. Suppose that the two singular orbits are bolts with $a_1$ collapsing at $s=0$ and $a_2$ collapsing
at $s=T$ and that the corresponding collapsing
speeds satisfy $n_-=n_+=1$ (case $\mathrm{R6}$
in Table~\ref{tab:compact}). Then we have
\begin{equation}\label{eq:pqbounds}
    0<p<2x,\qquad 0<q<2y\qquad\text{on}~\mathbb R.
\end{equation}
Moreover, the normalized variables
\begin{equation}\label{eq:de}
    d=\frac{p}{2x},\qquad e=\frac{q}{2y}
\end{equation}
satisfy $0<d,e<1$ on $\mathbb R$ and
\begin{equation}\label{eq:delimits}
\begin{aligned}
    \lim_{\tau\to-\infty}(d,e)&=(1/2,1),\\
    \lim_{\tau\to+\infty}(d,e)&=(1,1/2).
\end{aligned}
\end{equation}
\end{lem}

\begin{proof}
By \eqref{eq:G} and \eqref{eq:W}, we have
\begin{align*}
    \dot G
    &=(2(p-q-C)-G)G+(p+2x)(-W)+K^2,\\
    \frac{d}{d\tau}(-W)
    &=(2V-4T_1)(-W)+4yG.
\end{align*}
Since $p+2x>0$ and $y>0$, the system for $(G,-W)$
has positive off-diagonal coefficients and
a nonnegative source term $(K^2,0)$.
Consequently, the region
\[
    \mathcal D=\{G\geq0,\ W\leq0\}
\]
is forward invariant.

Suppose that $W(\tau_0)\leq0$ for some
$\tau_0\in\mathbb R$.
By Lemma~\ref{lem:Gneg}, we must have
$G(\tau_0)\geq0$.
It then follows from the forward invariance
of $\mathcal D$ that
\[
    G(\tau)\geq0,\qquad W(\tau)\leq0
    \quad\text{for all }\tau\geq\tau_0.
\]
However, by \eqref{eq:difflimits},
\[
    \lim_{\tau\to+\infty}W(\tau)=2-n_+=1,
\]
which is a contradiction.
Therefore, $W=2y-q>0$ on $\mathbb R$.

Now we reverse the interval and interchange the
orbit directions $1$ and $2$ replace
\[
    (S,T_1,p,q,V)
    \quad\text{by}\quad
    (T_1,S,q,p,-V).
\]
Since $n_-=n_+=1$, the same argument applies
to the reversed solution and yields $2x-p>0$.
Together with the positivity of $p$ and $q$,
this proves \eqref{eq:pqbounds}.

We next establish the endpoint limits
in \eqref{eq:delimits}.
At the left bolt, let $r=s$ and
\[
    u=\log(a_3/a_2).
\]
By Lemma~\ref{lem:compactorder}, we have $u>0$
on the regular part.
Moreover, the smoothness condition
\eqref{eq:smooth1} implies that
\begin{align}\label{eq:u-U-expansion}
    u(r)=r^4U(r),
\end{align}
where $U$ is a smooth even function.
In particular, $U(0)\geq0$. From the ratio equation \eqref{eq:ratio}, we can get
\begin{equation}\label{eq:u4}
    u''+(\log\mu)'u'
    =
    \left(
        \frac{16\cosh u}{a_1^2}
        -\frac{8}{a_2a_3}
    \right)\sinh u.
\end{equation}
By \eqref{eq:diff-left-smooth} and
\eqref{eq:diff-end-asymptotics}, we have
\[
    a_1=r+O(r^3),\qquad
    (\log\mu)'=\frac1r+O(r).
\]
Together with $u=O(r^4)$ by \eqref{eq:u-U-expansion}, equation \eqref{eq:u4} takes the form
\[
    u''+\left(\frac1r+O(r)\right)u'
    -\left(\frac{16}{r^2}+O(1)\right)u=0.
\]
Now we can applying Lemma~\ref{lem:rs} with $k=1$ and $m=4$ to get that $U(0)=0$ would imply $u(r)=0$ for some positive $r$, contradicting the positivity of $u$ on the regular part. Hence, $U(0)>0$. Moreover, since $U$ is smooth and even, we can use \eqref{eq:u-U-expansion} to get
\begin{align*}
    u&=U(0)r^4+O(r^6),\\
    u'&=4U(0)r^3+O(r^5).
\end{align*}
By $P=a_1e^{-u}$ in \eqref{eq:diffvars},
$a_1=r+O(r^3)$ and $u=O(r^4)$, we obtain
\[
    P=r+O(r^3).
\]
Consequently,
\begin{align*}
    q&=Pu'=4U(0)r^4+O(r^6),\\
    2y&=2(1-e^{-2u})
       =4U(0)r^4+O(r^6).
\end{align*}
As $U(0)>0$, we conclude that
\[
    \lim_{\tau\to-\infty}e
    =\lim_{r\to0}\frac{q}{2y}=1.
\]
For the limit of $d$ as $\tau\to-\infty$, \eqref{eq:difflimits} implies that
\[
    \lim_{\tau\to-\infty}d
    =\frac{n_-}{2}=\frac12.
\]

Finally, applying the same argument to the
reversed solution, which interchanges $d$ and $e$,
we obtain
\[
    \lim_{\tau\to+\infty}d=1,\qquad
    \lim_{\tau\to+\infty}e=\frac12.
\]
This completes the proof.
\end{proof}

To rule out a first meeting, we compare $d$ with its initial
value $1/2$ while $e\geq1/2$. The term independent of $d-1/2$ in
\eqref{eq:dhalf} below is $V-S-2y$. The following estimate gives
precisely the sign we need.

\begin{lem}\label{lem:forbidden}
Under the hypotheses of Lemma~\ref{lem:speed1bounds},
for every $\tau\in\mathbb R$ satisfying
$e(\tau)\geq\tfrac12$, we have
\begin{equation}\label{eq:forbidden}
    V(\tau)<S(\tau)+2y(\tau).
\end{equation}
\end{lem}

\begin{proof}
Equations \eqref{eq:ST}--\eqref{eq:pq} give
\begin{align}
 \dot d&=2Vd+4Sd^2-2(S+y),\label{eq:dprime}\\
 \dot e&=2Ve-4T_1e^2+2(T_1+x)\notag\\
 &=2Ge+2(1-e)\big(T_1(1+2e)+x\big).\label{eq:eprime}
\end{align}
Suppose that there exists
$\tau_0\in\mathbb R$ such that
\[
    e(\tau_0)\geq\frac12,\qquad
    V(\tau_0)\geq S(\tau_0)+2y(\tau_0).
\] 
Then at $\tau_0$ we have
\begin{align}\label{eq:contra-assump-GW}
    G=V-S+y\geq3y,\qquad W=2y(1-e)\leq y.
\end{align}
Since $W>0$ by Lemma~\ref{lem:speed1bounds}, these inequalities give
$G\geq3W$ at $\tau_0$. Now we claim that the region
\[
   \mathcal{D}^{\pr}=\lbrace G\geq3W,\; e\geq\tfrac12  \rbrace
\]
is forward invariant. On the boundary $G=3W$, we have $V=C+3W$. By \eqref{eq:G}--\eqref{eq:W}, we obtain
\begin{align*}
    \dot G-3\dot W
    &= K^2-G^2+2(p-q-C)G-(p+2x)W \\
    &\quad -3(2V-4T_1)W+12yG \\
    &= K^2-27W^2
    +W(5p-6q-12C-2x+12T_1+36y) \\
    &= K^2+W\big(5(p+2x)+21q-18y\big),
\end{align*}
where in the last equality we have used $C=T_1-x$
and $W=2y-q$. Since $e\geq 1/2$ in $D'$, we have
$q=2ye\geq y$. Together with $W>0$ by Lemma \ref{lem:speed1bounds}
and the positivity of $p,x,y$, this yields
\begin{equation}
    \dot G-3\dot W
    =K^2+W\big(5(p+2x)+21q-18y\big)
    \geq K^2+W\big(5(p+2x)+3y\big)>0.
\end{equation}
 Moreover, throughout $\mathcal{D}^\prime$, $G\geq 3W>0$ and $1/2\leq e<1$ by Lemma \ref{lem:speed1bounds}. Hence, using \eqref{eq:eprime} we can get $\dot e>0$. This proves
the claim that $\mathcal{D}^{\prime}$ is forward invariant. From this we can get $\dot e>0$ for all $\tau\geq\tau_0$. Consequently, for any $\tau_1>\tau_0$,
\[
    \lim_{\tau\to+\infty}e(\tau)
    \geq e(\tau_1)>e(\tau_0)\geq\frac12.
\]
This contradicts the endpoint limit
$e(+\infty)=\frac12$ in \eqref{eq:delimits}. This contradiction proves this lemma.
\end{proof}

\begin{prop}\label{prop:R6}
There is no smooth compact shrinking gradient Ricci soliton with the boundary conditions of case $\mathrm{R6}$ in Table~\ref{tab:compact}. 
\end{prop}

\begin{proof}
Suppose there exists a smooth compact shrinking gradient Ricci soliton $(M^4,g,f)$
with the boundary conditions of case $\mathrm{R6}$
in Table~\ref{tab:compact}.
After rescaling the metric, we may assume that
$\lambda=1$ in \eqref{eq:soliton}.
By Lemmas~\ref{lem:lift} and \ref{lem:compact-reduction}, the potential function $f$ is invariant and the metric $g$ takes the diagonal form \eqref{eq:diag} on the regular part.

As in the beginning of this section, we label the orbit directions so that $a_1$ and $a_2$ collapse at $s=0$ and $s=T$ respectively. In case $\mathrm{R6}$ of Table~\ref{tab:compact}, both collapsing speeds are equal to one, i.e., $n_-=n_+=1$.
Let the variables be defined as in
\eqref{eq:diffvars}--\eqref{eq:pqvars} and $d,e$
be the normalized variables defined in \eqref{eq:de}.
In particular, $\tau$ ranges over $\mathbb R$. By Lemma~\ref{lem:speed1bounds}, we have $0<d,e<1$
on $\mathbb R$ and
\[
    \lim_{\tau\to-\infty}(d,e)
        =\left(\frac12,1\right),\qquad
    \lim_{\tau\to+\infty}(d,e)
        =\left(1,\frac12\right).
\]
Consequently, there exists a first finite time
$\tau_c$ at which $d(\tau_c)=e(\tau_c)$.
By the choice of $\tau_c$, we have
\[
    d(\tau)<e(\tau)
    \quad\text{for all }\tau<\tau_c,
\]
and $(\dot d-\dot e)(\tau_c)\geq0$.
Evaluating \eqref{eq:dprime}--\eqref{eq:eprime}
at $\tau_c$, we obtain
\[
    0\leq\dot d-\dot e=4(S+T_1)d^2-4.
\]
Since $0<S,T_1<1$ by \eqref{eq:S-T1-xypq-ineq}, it follows that
\begin{align}\label{eq:d-e-sqrt2}
    d(\tau_c)=e(\tau_c)
    \geq\frac{1}{\sqrt{S(\tau_c)+T_1(\tau_c)}}
    >\frac{1}{\sqrt2}.
\end{align}
Let $(\alpha,\beta)$ be the connected component
of $\{\tau\in\mathbb R:e(\tau)>1/2\}$
containing $\tau_c$.
By Lemma~\ref{lem:forbidden}, we have
\begin{align}\label{eq:V-ineq-Sy}
    V<S+2y
    \quad\text{on }(\alpha,\beta).
\end{align}
On the other hand, rewriting \eqref{eq:dprime}
gives
\begin{equation}\label{eq:dhalf}
\begin{aligned}
    \frac{d}{d\tau}(d-\tfrac12)
    &=B(\tau)(d-\tfrac12)+V-S-2y,\\
    B(\tau)&=2V+4S(d+\tfrac12).
\end{aligned}
\end{equation}
Let $\rho(\tau)$ be the positive integrating factor defined by
\[
    \rho(\tau)
    =\exp\left(-\int_{\tau_c}^{\tau}B(t)\,dt\right).
\]
Then by \eqref{eq:V-ineq-Sy} and \eqref{eq:dhalf} we can get
\begin{align}\label{eq:rho-d-monoto}
    \frac{d}{d\tau}
    \left[\rho(d-\tfrac12)\right]
    &=\rho(V-S-2y)<0\qquad\text{on}~(\alpha,\tau_c].
\end{align}

If $\alpha$ is finite, then the continuity of $e$
and the definition of $(\alpha,\beta)$ imply that
$e(\alpha)=1/2$. Since $\alpha<\tau_c$, we have
\[
    d(\alpha)<e(\alpha)=\frac12.
\]
Therefore,
\begin{align}\label{eq:rho-d-alpha-finite}
    \rho(\alpha)(d(\alpha)-\tfrac12)<0.
\end{align}

If $\alpha=-\infty$, then by \eqref{eq:delimits},
we have
\begin{align}\label{eq:d-asy}
    d\longrightarrow \frac{1}{2}\qquad\text{as}~\tau\to-\infty.
\end{align}
To control the integrating factor, we use the
smoothness conditions at the left speed-one bolt.
By \eqref{eq:boltsmooth}, \eqref{eq:smooth1}
and \eqref{eq:generalend}, we have as $s\to 0$,
\begin{align*}
    a_1&=s+O(s^3),\\
    a_2,a_3&=b_0+O(s^2),\qquad b_0>0,\\
    h&=O(s),\qquad \ell_3=O(s).
\end{align*}
Consequently, by the definitions in
\eqref{eq:diffvars}--\eqref{eq:pqvars},
\begin{equation}\label{eq:PSV-asy}
    \begin{aligned}
        P&=\frac{a_1a_2}{a_3}=s+O(s^3),\\
    S&=\frac{a_1^2}{a_3^2}=O(s^2),\\
    V&=P(h/2-\ell_3)=O(s^2)
    \end{aligned}
\end{equation}
as $s\to 0$. By \eqref{eq:d-asy}, \eqref{eq:PSV-asy} and the definition of $B$ in \eqref{eq:dhalf}, we obtain $B=O(s^2)$ as $s\to0$. Moreover, since $P=s+O(s^3)$, we can get
\[
    \int_{-\infty}^{\tau(\varepsilon)}
    |B(\tau)|\,d\tau
    =\int_0^\varepsilon\frac{|B|}{P}\,ds
    <\infty.
\]
In particular, $B$ is absolutely integrable
near $\tau=-\infty$.
Hence $\rho$ has a finite positive limit
as $\tau\to-\infty$. Combining this with \eqref{eq:d-asy}, we have
\begin{align}\label{eq:rho-dtau-infty}
    \lim_{\tau\to-\infty}
    \rho(\tau)(d(\tau)-\tfrac12)=0.
\end{align}

In either case, \eqref{eq:rho-d-alpha-finite} or \eqref{eq:rho-dtau-infty}
and the strict decrease in \eqref{eq:rho-d-monoto} give
\[
    \rho(\tau_c)(d(\tau_c)-\tfrac12)<0.
\]
Since $\rho(\tau_c)=1$, we conclude that
\[
    d(\tau_c)<\frac12,
\]
contradicting the inequality
$d(\tau_c)>1/\sqrt2$ established in \eqref{eq:d-e-sqrt2}. This completes the proof.
\end{proof}

\subsection{The two unequal speeds on the projective plane}
In this subsection, we consider case $\mathrm{R2}$ in Table~\ref{tab:compact},
where the two collapsing directions are distinct
and the collapsing speeds are two and four.
We will show that any smooth compact shrinking
gradient Ricci soliton satisfying these boundary
conditions must be Einstein.

Suppose that the potential function $f$ is nonconstant. By Lemma~\ref{lem:sign}, we may
orient the geodesic so that
\begin{align}\label{eq:sign-h-assumption}
    h<0\qquad\text{on}~(0,T).
\end{align}
We begin by introducing auxiliary quantities and
establishing their sign properties near the right
bolt for both possible speed orders.

\begin{lem}\label{lem:different-CP2-first}
    Let $(M^4,g,f)$ be a compact simply connected
cohomogeneity one shrinking gradient Ricci soliton
with $\lambda=1$ and diagonal metric \eqref{eq:diag}. Suppose that the two singular orbits are bolts with $a_1$ collapsing at $s=0$ and $a_2$ collapsing
at $s=T$ and that the corresponding collapsing
speeds satisfy
\[
    (n_-,n_+)=(4,2)\quad\text{or}\quad(2,4)
\]
(case $\mathrm{R2}$ in Table~\ref{tab:compact}).
Let
\begin{equation}\label{eq:Avars}
 A_i=\ell_i+R_j+R_k-R_i,\qquad A=A_3=(\vartheta+C)/P.
\end{equation}
Then
\begin{equation}\label{eq:AG}
 G=K-PA,\qquad P(A_2-A)=W.
\end{equation}
Moreover, if we further assume \eqref{eq:sign-h-assumption}, then
\begin{equation}\label{eq:A2ineq}
 A\geq0\quad\Longrightarrow\quad G<0,\quad W>0,\quad A_2>A.
\end{equation}
\end{lem}

\begin{proof}
    Equation \eqref{eq:AG} follows directly from \eqref{eq:GWE}. Since $K<0$ by our assumption \eqref{eq:sign-h-assumption} and $P>0$ by the definition in \eqref{eq:diffvars}, Lemma \ref{lem:Gneg} and \eqref{eq:AG} gives \eqref{eq:A2ineq}.
\end{proof}

\begin{lem}\label{lem:Aterminal}
Under the hypotheses of Lemma \ref{lem:different-CP2-first}, $A<0$ near the right endpoint, i.e., $A(s)<0$ for $s$ sufficiently close to $T$.
\end{lem}

\begin{proof}
Let $r=T-s$. By the assumptions in Lemma \ref{lem:different-CP2-first}, there are two cases need to be considered as follows.
\begin{align*}
    (n_-,n_+)=(2,4)\qquad\text{or}\qquad (n_-,n_+)=(4,2).
\end{align*}
First suppose that the right bolt has speed four. By \eqref{eq:smooth4} and Lemma \ref{lem:compactorder},
\begin{align}\label{eq:precise-n-4}
    a_2=4r+O(r^3),\quad a_1=b_0-\gamma r+O(r^2),\quad a_3=b_0+\gamma r+O(r^2),\quad \gamma\geq0,
\end{align}
where $b_0=a_1(T)=a_3(T)>0$. Let $u=\log(a_1/a_3)$. Then Lemma \ref{lem:compactorder} also tells us that
\begin{align}\label{eq:u-sign}
    u<0\qquad\text{on}~(0,T).
\end{align}
In the $r$ variable, \eqref{eq:ratio} gives
\[
 u_{rr}+(1/r+O(r))u_r=\left(\frac{16\cosh u}{a_2^2}-\frac8{a_1a_3}\right)\sinh u=(r^{-2}+O(1))u.
\]
 If $\gamma=0$, then by \eqref{eq:precise-n-4} and the definition of $u$ we can get that $u/r$ is smooth with zero initial value. If so, Lemma \ref{lem:rs} with $k=m=1$ forces $u\equiv0$, which contradicts \eqref{eq:u-sign}. Thus $\gamma>0$. Since $\partial_s=-\partial_r$, by the definitions of $\ell_i,R_i$ in \eqref{eq:diagonalvars} we obtain
\[
 \ell_3=-\gamma/b_0+O(r),\quad R_1-R_3=-\gamma/b_0+O(r),\quad R_2=O(r).
\]
This implies that
\begin{align*}
    A=\ell_3+R_1+R_2-R_3=-2\gamma/b_0+O(r)<0
\end{align*}
for sufficiently small $r>0$.

Suppose instead that the right bolt has speed two.
By \eqref{eq:boltsmooth} and \eqref{eq:smooth2},
with the indices $1$ and $2$ interchanged, we have as $r\to 0$,
\begin{align*}
    a_2&=2r+\alpha r^3+O(r^5),\\
    a_i&=b_0+c_i r^2+O(r^4),\qquad i=1,3,
\end{align*}
where $b_0>0$. Then we can get as $r\to 0$,
\begin{align*}
    r_1+r_3
    =4R_2(R_1+R_3-R_2)
    =4\frac{a_1^2+a_3^2-a_2^2}{a_1^2a_3^2}
    \to\frac{8}{b_0^2}
\end{align*}
and
\[
 \ell_1+\ell_3=-2(c_1+c_3)r/b_0+O(r^3),\qquad \xi=-1/r+O(r).
\]
Adding the tangential soliton equations
\eqref{eq:diff-tangential} for $i=1,3$
and taking the limit as $r\to0$, we obtain
\[
    \frac{2(c_1+c_3)}{b_0}
    =\frac{8}{b_0^2}-2-\frac{2(c_1+c_3)}{b_0}
\]
Hence,
\[
    c_1+c_3=\frac{2}{b_0}-\frac{b_0}{2}.
\]
By the radial soliton equation \eqref{eq:diff-radial},
\begin{align*}
   0< \beta:=h'(T)
    &=1+3\alpha+\frac{2(c_1+c_3)}{b_0}\\
    &=3\alpha+\frac{4}{b_0^2},
\end{align*}
where the positivity follows from $h<0$, $h(T)=0$
and Lemma~\ref{lem:sign}.

Using $\partial_s=-\partial_r$ and the identity
\[
    R_1+R_3
    =\frac{1}{a_2}
    \left(2+\frac{(a_1-a_3)^2}{a_1a_3}\right),
\]
we obtain the expansions
\begin{align*}
    \ell_2&=-\frac1r-\alpha r+O(r^3),\\
    R_1+R_3&=\frac1r-\frac{\alpha}{2}r+O(r^3),\\
    R_2&=\frac{2r}{b_0^2}+O(r^3).
\end{align*}
Consequently, by \eqref{eq:Avars},
\begin{align*}
    A_2
    &=\ell_2+R_1+R_3-R_2\\
    &=-\frac12
      \left(3\alpha+\frac4{b_0^2}\right)r+O(r^3)\\
    &=-\frac{\beta}{2}r+O(r^3)<0
\end{align*}
for all sufficiently small $r>0$.
By \eqref{eq:A2ineq}, the inequality $A\geq0$
would imply $A_2>A\geq0$, a contradiction.
Therefore, $A<0$ near the right bolt in either case.
\end{proof}

\begin{lem}\label{lem:ThetaA}
Under the hypotheses and notation of Lemma \ref{lem:Aterminal}, let $\Theta=\cL P/P$. Then
\begin{equation}\label{eq:ThetaA}
  \Theta=\frac2{P^2}(C^2-4xy-pq-(P\ell_3)^2).
\end{equation}
In particular, $A\leq0$ implies $\Theta<0$.
\end{lem}

\begin{proof}
Since $P'/P=\ell_1+\ell_2-\ell_3$, the tangential equations \eqref{eq:diff-tangential} give
\begin{equation}\label{eq:Theta-eq}
    \begin{aligned}
        \Theta
        &=\left(\frac{P'}P\right)'+\left(\frac{P'}P\right)^2+\xi\frac{P'}P+1-\cS\\
    &=r_1+r_2-r_3+\left(\frac{P'}P\right)^2-\cS\\
    &=r_1+r_2-r_3
      +2(\ell_1\ell_2-\ell_1\ell_3-\ell_2\ell_3).
    \end{aligned}
\end{equation}
By \eqref{eq:ricorbit} and the definitions in
\eqref{eq:diffvars}--\eqref{eq:pqvars}, we have
\begin{equation}\label{eq:Prell-identity}
    \begin{aligned}
        P^2(r_1+r_2-r_3)&=2C^2-8xy,\\
    P^2(\ell_1\ell_2-\ell_1\ell_3-\ell_2\ell_3)
        &=-pq-(P\ell_3)^2.
    \end{aligned}
\end{equation}
Then \eqref{eq:ThetaA} follows from substituting \eqref{eq:Prell-identity} into \eqref{eq:Theta-eq}.

Now suppose that $A\leq0$.
Since $PA=P\ell_3+C$ by \eqref{eq:Avars}, we have $P\ell_3\leq-C$. If $C\geq0$, then $(P\ell_3)^2\geq C^2$ and hence
\[
        C^2-4xy-pq-(P\ell_3)^2
    \leq-4xy-pq<0.
\]
If $C<0$, then
\[
    x=T_1-C>-C,\qquad y=S-C>-C,
\]
which implies that
\[
    C^2-4xy<-3C^2<0.
\]
In either case, by \eqref{eq:S-T1-xypq-ineq}
and \eqref{eq:ThetaA}, we conclude that $\Theta<0$.
\end{proof}

\begin{prop}\label{prop:R2}
Let $(\mathbb{CP}^2,g,f)$ be a shrinking gradient Ricci soliton with the diagonal metric and boundary conditions of $\mathrm{R2}$ in Table~\ref{tab:compact}. Then $f$ is constant.
\end{prop}

\begin{proof}
Suppose that $f$ is nonconstant.
After rescaling the metric, we may assume that
$\lambda=1$ in \eqref{eq:soliton}.
By Lemma~\ref{lem:lift} and Lemma~\ref{lem:sign}, the potential function $f$
is invariant and we may orient the geodesic such that $h$ satisfies \eqref{eq:sign-h-assumption}. As before, we label the orbit directions so that $a_1$ and $a_2$ collapse at $s=0$ and $s=T$ respectively with
\[
    (n_-,n_+)=(4,2)\quad\text{or}\quad(2,4).
\]
Moreover, we can also define the variables as in \eqref{eq:diffvars}--\eqref{eq:pqvars},
\eqref{eq:GWE} and \eqref{eq:Avars}.

Let $u=h/P$, $\Theta=\cL P/P$. Near each bolt, let $r$ denote the distance to that bolt.  By \eqref{eq:diffvars} and the smoothness conditions \eqref{eq:diff-left-smooth}--\eqref{eq:diff-right-smooth}, $P/r$ extends smoothly to $r=0$ with

\[
    \lim_{s\to0}\frac{P}{s}=n_->0,
    \qquad
    \lim_{s\uparrow T}\frac{P}{T-s}=n_+>0.
\]
Moreover, by the smoothness of $h$ and
\eqref{eq:potential-boundary}, $h/r$ also extends
smoothly to both bolts. Hence
\[
    u=\frac{h/r}{P/r}
\]
extends smoothly to both endpoints.
By \eqref{eq:diff-end-asymptotics} and $P=O(r)$,
we have $\mu P^2=O(r^3)$. Consequently,
\begin{equation}\label{eq:fluxenddiff}
    \lim_{s\to0}\mu P^2u'
    =\lim_{s\uparrow T}\mu P^2u'=0.
\end{equation}

Now we have the following claim.
\begin{claim}\label{claim:sign-A}
    $A\leq 0$ on $(0,T)$.
\end{claim}

\begin{proof}[Proof of Claim~\ref{claim:sign-A}]
    Suppose that $A>0$ somewhere and let
\[
    s_*=\sup\{s\in(0,T):A(s)>0\}.
\]
By Lemma~\ref{lem:Aterminal} and our assumption, we have $0<s_*<T$. From the definition of $s_*$ and the smoothness of $A$, we obtain
\[
    A(s_*)=0,\qquad A'(s_*)\leq0,
\]
and
\begin{align*}
    A\leq0\qquad \text{on}~[s_*,T).
\end{align*}
It follows from Lemma~\ref{lem:ThetaA} that
$\Theta<0$ on $[s_*,T)$.
Integrating \eqref{eq:flux} from $s_*$ to $T$
and using \eqref{eq:fluxenddiff}, we obtain
\[
    \mu P^2u'(s_*)
    =\int_{s_*}^T\Theta\mu Ph\,ds>0,
\]
where the strict inequality follows from
$\Theta<0$ and $h<0$.
In particular, $u'(s_*)>0$.

On the other hand, since $A(s_*)=0$,
\eqref{eq:Avars} and \eqref{eq:AG} give
\[
        G=K,\qquad P\ell_3=-C,\qquad P'=p-q-C
\]
at $s_*$. By the definitions of $\tau$ and $K$ in
\eqref{eq:diffvars}--\eqref{eq:pqvars}, we have
\[
    \dot K=KP'+\frac{P^2h'}{2}.
\] 
Differentiating $PA=K-G$
with respect to $\tau$ and using \eqref{eq:G},
we obtain at $s_*$,
\begin{align*}
       P^2A'=\dot K-\dot G
          =\frac{P^3}{2}u'+(p+2x)W>0,
\end{align*}
where we used $u'(s_*)>0$, $p+2x>0$ and \eqref{eq:A2ineq}. This contradicts $A'(s_*)\leq0$.
Therefore, $A\leq0$ on $(0,T)$.
\end{proof}

Now we can apply Lemma~\ref{lem:ThetaA} once again to obtain $\Theta<0$ on the entire interval.
Hence, \eqref{eq:flux} gives
\[
    (\mu P^2u')'=-\Theta\mu Ph<0
    \qquad\text{on }(0,T).
\]
Thus $\mu P^2u'$ is strictly decreasing on $(0,T)$,
which contradicts the two vanishing boundary limits
in \eqref{eq:fluxenddiff}. This contradiction forces that $h\equiv0$ and hence $f$ is constant.
\end{proof}

\section{Compact biaxial solutions}

Throughout this section, $(M^4,g,f)$ is a shrinking
gradient Ricci soliton satisfying the compact hypotheses
in Table~\ref{tab:compact} with case $\mathrm{R4}$
or $\mathrm{R5}$ and the normalization $\lambda=1$
in \eqref{eq:soliton}. We assume that the potential
function $f$ is nonconstant.

By Lemmas~\ref{lem:lift} and \ref{lem:compact-reduction},
the potential function $f$ is invariant and the metric
$g$ takes the diagonal form \eqref{eq:diag}.
By Lemma~\ref{lem:sign}, we may orient the geodesic
so that
\begin{equation}\label{eq:bix-sign-h}
    h>0\qquad\text{on }(0,T).
\end{equation}
We label the orbit directions so that $a_1$ is the
collapsing coefficient at the bolt in case $\mathrm{R4}$
and at both bolts in case $\mathrm{R5}$.
By Lemma~\ref{lem:compactorder}(1), we have
$a_1<a_2=a_3$ on $(0,T)$.
Writing $a=a_1$ and $b=a_2=a_3$, we obtain
\begin{equation}\label{eq:biaxial}
    g=ds^2+a^2\sigma_1^2+b^2(\sigma_2^2+\sigma_3^2),
    \qquad 0<a<b,\quad 0<s<T.
\end{equation}

Let $h,H,\cS,\xi,\mu$ be defined as in
\eqref{eq:notations}. By \eqref{eq:xi},
\eqref{eq:diagsystem} and \eqref{eq:ricorbit},
the soliton equations reduce to
\begin{align}
    a''&=\frac{2a^3}{b^4}-\frac{2a'b'}{b}
          +ha'-a,
    \label{eq:bixa}\\
    b''&=\frac4b-\frac{2a^2}{b^3}
          -\frac{a'b'}a-\frac{(b')^2}b+hb'-b,
    \label{eq:bixb}\\
    h'&=1+\frac{a''}a+2\frac{b''}b.
    \label{eq:bixh}
\end{align}

Near a singular orbit, let $r$ denote the distance
to that orbit, which means that $r=s$ at the left endpoint and $r=T-s$ at the right endpoint. At a bolt of collapsing speed $n$, by
\eqref{eq:boltsmooth}, we have
$a=nr+O(r^3)$ and $b\to b_0>0$.
Moreover, by \eqref{eq:generalend} and
\[
    \partial_r\log\mu
    =\frac{\partial_r a}{a}
      +2\frac{\partial_r b}{b}-\partial_r f,
\]
we have $\partial_r b=O(r)$.
Consequently,
\begin{equation}\label{eq:bix-bolt-smooth}
\begin{aligned}
    a&=nr+O(r^3),&
    \partial_r a&=n+O(r^2),\\
    b&=b_0+O(r^2),&
    \partial_r b&=O(r).
\end{aligned}
\end{equation}

At a fixed point, by \eqref{eq:fixedsmooth},
we have
\begin{equation}\label{eq:bix-fixed-smooth}
\begin{aligned}
    a,b&=r+O(r^3),\\
    \partial_r a,\partial_r b&=1+O(r^2).
\end{aligned}
\end{equation}
Furthermore, by \eqref{eq:boundary-h} and
\eqref{eq:generalend}, we have
\[
    h(0)=h(T)=0,\qquad
    h=O(r),\qquad h'=O(1).
\]
In particular, $h/r$ extends smoothly to $r=0$.

In this section, we will show that any such
shrinking gradient Ricci soliton satisfies
either $bb'=a$ or $bb'=-a$ on the entire
regular interval. We begin by introducing
a change of variables and deriving a comparison
system common to both cases.

\subsection{The biaxial comparison equations}

For our use, we adapt the variables of \cite[Proposition~4.1 and (6.2)]{DRT} to the compact problem. Let
\begin{equation}\label{eq:bixvars}
\begin{gathered}
        z=\frac{a}{b^2},\qquad d\tau=z\,ds,\qquad
    S=\left(\frac ab\right)^2,\qquad
    \nu=b\left(\frac ab\right)',\\
    \vartheta=\frac{bb'}a,\qquad c=\frac ha,\qquad
    K=\frac{b^2c}{2},\qquad V=K-\vartheta,
\end{gathered}
\end{equation}
where a prime denotes differentiation with respect to $s$ and a dot denotes differentiation with respect to
$\tau$. In particular,
\[
    \frac{d}{d\tau}=\frac1z\frac{d}{ds}.
\]
Note that in this section the time change is $d\tau=(a/b^2)\,ds$ in place of $d\tau=ds/P$ in Section~3 and the variables $S,K,V$ also have new meanings.

By \eqref{eq:biaxial} and \eqref{eq:bix-sign-h},
we have
\begin{equation}\label{eq:bix-positivity}
   0<S<1,\qquad z,c,K>0
    \qquad\text{on }(0,T).
\end{equation}

At a left bolt of speed $n$, we can take the limit in \eqref{eq:bixb} to obtain 
\[
    b''(0)=\frac4{b_0}-b''(0)-b_0,
\]
where $b_0=b(0)$. Hence,
\[
    b''(0)=\frac2{b_0}-\frac{b_0}{2}.
\]
It follows from \eqref{eq:bixvars} and \eqref{eq:bix-bolt-smooth} that
\begin{equation}\label{eq:bixbolt}
\begin{aligned}
    \vartheta(0)&=\lim_{s\to 0}\frac{b b^\pr}{a}=\frac{b_0b^{\pr\pr}(0)}{n}=\frac{2-b(0)^2/2}{n},\\
    \nu(0)&=n,\qquad c(0)=\frac{h'(0)}n>0,
\end{aligned}
\end{equation}
where the positivity of $c(0)$ follows from
\eqref{eq:bix-sign-h} and Lemma~\ref{lem:sign}.

Similarly, at a right bolt of collapsing speed $n$,
using $r=T-s$ we obtain
\begin{equation}\label{eq:bixboltR}
\begin{aligned}
    \vartheta(T)&=-\frac{2-b(T)^2/2}{n},\\
    \nu(T)&=-n,\qquad c(T)=-\frac{h'(T)}n>0.
\end{aligned}
\end{equation}

At a fixed point, by \eqref{eq:bix-fixed-smooth},
we have $S\to1$ and $K\to0$. Moreover,
$\vartheta\to1$ at a left fixed point and
$\vartheta\to-1$ at a right fixed point.

We now derive the differential equations satisfied
by these variables.

\begin{lem}\label{lem:biaxsys}
Let $(M^4,g,f)$ be a compact simply connected
cohomogeneity one shrinking gradient Ricci soliton
with $\lambda=1$, invariant potential and biaxial
metric \eqref{eq:biaxial}. Suppose that the boundary
conditions are those of case $\mathrm{R4}$ or
$\mathrm{R5}$ in Table~\ref{tab:compact} with $a$
collapsing at the bolt or at both bolts and that
$h>0$ on $(0,T)$. In addition to the variables in \eqref{eq:bixvars}, let
\begin{align}\label{eq:def-sigma-Phi}
    \sigma=e^{-f}a^3b^2,\qquad
    \Phi=\sigma c'.
\end{align}
Then the following equations hold on the regular
interval.
\begin{equation}\label{eq:thetaflux}
        \vartheta'=z(\vartheta^2-1)+\frac{b^2}{2}c',\qquad
    \Phi'=2\sigma z^2c(\vartheta^2-1),
\end{equation}
\begin{equation}\label{eq:Snubix}
    \dot S=2\nu,\qquad 
    \dot\nu=2V\nu-4(1-S),
\end{equation}
\begin{equation}\label{eq:Vbix}
    \dot V=1-V^2+K^2,\quad
        \dot K=2\vartheta K+\frac{b^2}{2}\dot c,\quad
    \dot\vartheta=\vartheta^2-1+\frac{b^2}{2}\dot c.
\end{equation}
Moreover,
\begin{equation}\label{eq:thetaode}
        \ddot\vartheta+\left(4\frac{\nu}{S}-2K\right)\dot\vartheta
    =2\left(2\frac{\nu}{S}+\vartheta\right)(\vartheta^2-1).
\end{equation}
The flux $\Phi$ satisfies the boundary conditions
\begin{equation}\label{eq:bix-flux-limits}
    \lim_{s\to0}\Phi(s)
    =\lim_{s\uparrow T}\Phi(s)=0.
\end{equation}
\end{lem}

\begin{proof}
By \eqref{eq:bixa} and \eqref{eq:bixh}, we have
\[
    h'-h\frac{a'}a
    =2\left(\frac{b''}b
             -\frac{a'b'}{ab}+z^2\right).
\]
Since $c'=a^{-1}(h'-ha'/a)$, differentiating
$\vartheta=bb'/a$ gives
\begin{align*}
    \vartheta'
    =\frac{(b')^2+bb''}{a}
      -\frac{bb'a'}{a^2}
    =z(\vartheta^2-1)+\frac{b^2}{2}c'..
\end{align*}
This proves the first equation in \eqref{eq:thetaflux}.

By the definition of $\cL$ in Lemma~\ref{lem:potential}
and the soliton equation \eqref{eq:bixa}, we have
\begin{align*}
    \frac{\cL a}{a}
    &=\frac{a''}a+\xi\frac{a'}a+1-\cS\\
    &=2z^2(1-\vartheta^2).
\end{align*}
Since $\mu a^2=\sigma$ and $c=h/a$,
applying \eqref{eq:flux} with $P=a$ yields
\[
    (\sigma c')'=2\sigma z^2c(\vartheta^2-1),
\]
which is the second equation in \eqref{eq:thetaflux}.

By \eqref{eq:bix-bolt-smooth} and
\eqref{eq:bix-fixed-smooth}, we have
$\sigma=O(r^3)$ at a bolt and $\sigma=O(r^5)$
at a fixed point. Since $c$ extends smoothly to
both endpoints, $c'$ is bounded there.
Consequently, \eqref{eq:bix-flux-limits} holds.

We next derive the equations for $S$ and $\nu$. For this calculation, we write $Q=a/b$. By \eqref{eq:ratio} with $L_{12}=\log Q$,
\[
    (\log Q)''+\xi(\log Q)'
    =\frac{4(Q^2-1)}{b^2}.
\]
Using $\xi=Q'/Q+3b'/b-h$, we obtain
\begin{equation}\label{eq:Qeq}
    Q''=\left(h-3\frac{b'}b\right)Q'
        +\frac{4Q(Q^2-1)}{b^2}.
\end{equation}
It follows from \eqref{eq:bixvars} that
\begin{align*}
    \dot S
    &=\frac{2QQ'}z=2\nu,\\
    \dot\nu
    &=\frac{b'Q'+bQ''}{z}\\
    &=2(K-\vartheta)\nu-4(1-S).
\end{align*}
Thus \eqref{eq:Snubix} holds.

By the definition of $D$ and the first equation
in \eqref{eq:thetaflux}, we have
\[
        \dot K=2\vartheta K+\frac{b^2}{2}\dot c,\qquad
    \dot\vartheta=\vartheta^2-1+\frac{b^2}{2}\dot c.
\]
Since $V=K-\vartheta$, we obtain
\begin{align*}
    \dot V
    &=1+2\vartheta K-\vartheta^2\\
    &=1-V^2+K^2.
\end{align*}
This proves \eqref{eq:Vbix}.

Finally, by \eqref{eq:bixvars} we have
\[
    \sigma z=e^{-f}a^4,\qquad
    \dot f=2K,\qquad
        \frac{\dot a}{a}=\frac{\nu}{S}+\vartheta.
\]
Rewriting the second equation in
\eqref{eq:thetaflux} in the $\tau$ coordinate
gives
\begin{equation}\label{eq:code}
        \ddot c+\left(4\frac{\nu}{S}+4\vartheta-2K\right)\dot c
    =2(\vartheta^2-1)c.
\end{equation}
By differentiating the last equation in
\eqref{eq:Vbix} and using \eqref{eq:code},
we obtain
\begin{align*}
    \ddot\vartheta
    &=2\vartheta\dot\vartheta
      +      +b^2\vartheta\dot c+\frac{b^2}{2}\ddot c\\
    &=2\vartheta\dot\vartheta
            +\left(2K-4\frac{\nu}{S}-2\vartheta\right)\frac{b^2}{2}\dot c+2K(\vartheta^2-1).
\end{align*}
Then \eqref{eq:thetaode} follows from substituting
$\frac{b^2}{2}\dot c=\dot\vartheta-(\vartheta^2-1)$
into the above equation.
\end{proof}

The following lemma reduces the desired conclusion
$\vartheta\equiv\pm1$ to excluding the possibility
that $1+\vartheta$ changes sign.

\begin{lem}\label{lem:thetaalternatives}
Under the hypotheses and notation of
Lemma~\ref{lem:biaxsys}, one of the following
three possibilities holds.
\begin{enumerate}
    \item $\vartheta\equiv1$ on $(0,T)$;
    \item $\vartheta\equiv-1$ on $(0,T)$;
    \item $\vartheta<1$ on $(0,T)$ and
    $w:=1+\vartheta$ takes both positive and
    negative values on $(0,T)$.
\end{enumerate}
Moreover, at each bolt, $\dot\vartheta$ has
the one-sided limit
\begin{equation}\label{eq:bix-theta-end}
    \lim_{r\to0}\dot\vartheta
    =\vartheta_0^2-1,
\end{equation}
where $\vartheta_0$ denotes the value of
$\vartheta$ at the corresponding bolt and $r$ denotes the distance to the corresponding singular orbit.
\end{lem}

\begin{proof}
We first show that $\vartheta\leq1$ on $(0,T)$.
Suppose that $\vartheta>1$ at some point
$s_0\in(0,T)$, and let $(\alpha,\beta)$ be
the connected component of
\[
    \{s\in(0,T):\vartheta(s)>1\}
\]
containing $s_0$.

If $\alpha>0$, then
\[
    \vartheta(\alpha)=1,\qquad
    \vartheta'(\alpha)\geq0.
\]
By the first equation in \eqref{eq:thetaflux},
we have $\Phi(\alpha)\geq0$.
If $\alpha=0$, then $\Phi(\alpha)=0$ by
\eqref{eq:bix-flux-limits}.
On the other hand, the second equation in
\eqref{eq:thetaflux} gives $\Phi'>0$
on $(\alpha,\beta)$.
Thus $\Phi>0$ on this interval and hence
\[
    \vartheta'
        =z(\vartheta^2-1)+\frac{b^2\Phi}{2\sigma}>0\qquad\text{on}~(\alpha,\beta)..
\]
If $\beta<T$, this contradicts
$\vartheta(\beta)=1$.
If $\beta=T$, the positivity and strict
monotonicity of $\Phi$ contradict the boundary
condition $\Phi(T)=0$.
Therefore, $\vartheta\leq1$ on $(0,T)$.

If $\vartheta(s_1)=1$ for some $s_1\in(0,T)$,
then $\vartheta$ attains its maximum at $s_1$ and hence  $\vartheta'(s_1)=0$. This shows that $\Phi(s_1)=0$ by \eqref{eq:def-sigma-Phi} and \eqref{eq:thetaflux}. The system
\[
\begin{aligned}
    \vartheta'
        &=z(\vartheta^2-1)+\frac{b^2\Phi}{2\sigma},\\
    \Phi'
    &=2\sigma z^2c(\vartheta^2-1)
\end{aligned}
\]
admits the solution $(\vartheta,\Phi)\equiv(1,0)$.
By uniqueness of solutions to this system on
the regular interval, we conclude that
$\vartheta\equiv1$.

Suppose now that $\vartheta<1$ on $(0,T)$.
Integrating the second equation in
\eqref{eq:thetaflux} and using
\eqref{eq:bix-flux-limits}, we obtain
\[
    0=2\int_0^T
    \sigma z^2c(\vartheta-1)(1+\vartheta)\,ds.
\]
Since $\sigma,z,c>0$ and $\vartheta-1<0$,
we conclude that either $1+\vartheta\equiv0$
or $1+\vartheta$ takes both positive and
negative values on $(0,T)$.

It remains to prove \eqref{eq:bix-theta-end}.
By \eqref{eq:bix-bolt-smooth}, near either bolt,
\[
    \sigma\asymp r^3,\qquad z\asymp r,
\]
$r$ denote the distance to the corresponding singular orbit. By \eqref{eq:bixbolt} and \eqref{eq:bixboltR},
both $c$ and $\vartheta$ have finite limits at
the corresponding bolts. Hence, using
$\sigma\asymp r^3$ and $z\asymp r$,
the second equation in \eqref{eq:thetaflux} we can get  $\Phi'=O(r^5)$. Together with \eqref{eq:bix-flux-limits},
this implies that
\[
    \Phi=O(r^6),\qquad
    c'=\frac{\Phi}{\sigma}=O(r^3).
\]
Consequently,
\[
    \dot c=\frac{c'}z=O(r^2)\to0.
\]
Then \eqref{eq:bix-theta-end} follows from
the last equation in \eqref{eq:Vbix}.
\end{proof}

\subsection{The same collapsing direction at two bolts}

In this subsection, we consider case $\mathrm{R5}$
in Table~\ref{tab:compact}, where the collapsing
directions at the two bolts are the same and both
collapsing speeds are equal to $n$.
We will show that if the potential function is
nonconstant, then $n=1$ and in the orientation
$h>0$, the metric coefficients satisfy $bb'=a$.

We begin by establishing several estimates for
the variables introduced in \eqref{eq:bixvars}.
By \eqref{eq:bix-bolt-smooth}, we have $z\asymp r$
near either bolt. Since $d\tau=z\,ds$, the new
coordinate $\tau$ ranges over a finite interval
$[\tau_-,\tau_+]$.

Let
\begin{equation}\label{eq:YB}
    Y=1-S,\qquad B=\frac{\nu}{Y}.
\end{equation}
By \eqref{eq:Snubix}, we have
\begin{equation}\label{eq:YBode}
    \dot Y=-2\nu,\quad
    \ddot Y=2V\dot Y+8Y,\quad
    \dot B=2(B^2+VB-2).
\end{equation}
By \eqref{eq:bixbolt} and \eqref{eq:bixboltR},
the endpoint values are given by
\begin{equation}\label{eq:YB-limits}
\begin{aligned}
    Y(\tau_-)&=Y(\tau_+)=1,\\
    B(\tau_-)&=n,\qquad B(\tau_+)=-n.
\end{aligned}
\end{equation}
 By \eqref{eq:bix-positivity}, \eqref{eq:bixbolt}
and \eqref{eq:bixboltR}, we can get $c>0$ on
$[\tau_-,\tau_+]$. Since $b>0$ at both bolts,
it follows from $K=b^2c/2$ that
\begin{align}\label{eq:strict-K}
    K>0\qquad \text{on}~[\tau_-,\tau_+].
\end{align}
Moreover, Lemma~\ref{lem:thetaalternatives} tells us that $\vartheta\leq1$. Consequently,
\begin{equation}\label{eq:bix-V-lower}
    V=K-\vartheta>-1
    \quad\text{on }[\tau_-,\tau_+].
\end{equation}

\begin{lem}\label{lem:n1}
Let $(M^4,g,f)$ be a compact simply connected
cohomogeneity one shrinking gradient Ricci soliton
with $\lambda=1$ and invariant potential and biaxial
metric \eqref{eq:biaxial}. Suppose that the boundary conditions are those of case $\mathrm{R5}$ in Table~\ref{tab:compact} with $a$ collapsing at both bolts of speed $n$ and that $h>0$ on $(0,T)$. Then $n=1$. 

Moreover, the function $Y$ defined
in \eqref{eq:YB} has a unique critical point
$\tau_m\in(\tau_-,\tau_+)$, which is a strict
minimum. In particular,
\begin{equation}\label{eq:Y-monotonicity}
\begin{aligned}
    \dot Y&<0
    &&\text{on }(\tau_-,\tau_m),\\
    \dot Y&>0
    &&\text{on }(\tau_m,\tau_+).
\end{aligned}
\end{equation}
\end{lem}

\begin{proof}
Suppose that $n\geq2$. By \eqref{eq:YB-limits},
we have $B(\tau_-)\geq2$.
At any point where $B=2$, the last equation
in \eqref{eq:YBode} gives
\[
    \dot B=4(1+V)>0,
\]
where the positivity follows from
\eqref{eq:bix-V-lower}.
Thus the region $B\geq2$ is forward invariant,
which contradicts $B(\tau_+)=-n$.
Therefore, $n=1$.

By \eqref{eq:YBode}, \eqref{eq:YB-limits} and the definition of $B$ in \eqref{eq:YB}, we have
\[
    \dot Y(\tau_-)=-2n<0,\qquad
    \dot Y(\tau_+)=2n>0.
\]
Hence $\dot Y$ vanishes at some interior point.
At any point where $\dot Y=0$,
\eqref{eq:YBode} gives
\[
    \ddot Y=8Y>0,
\]
since $Y=1-S>0$ by \eqref{eq:bix-positivity}. Consequently, at each zero of $\dot Y$,
the function $\dot Y$ changes sign from
negative to positive.
It follows that $\dot Y$ has exactly one zero
$\tau_m$, which proves the remaining assertions.
\end{proof}

We next establish an upper bound for $V$
on the interval where $Y$ is decreasing.

\begin{lem}\label{lem:Vbranch}
Under the hypotheses and notation of
Lemma~\ref{lem:n1}, we have
\begin{equation}\label{eq:Vbranch}
    V(\tau)<1
    \quad\text{for all }\tau\in[\tau_-,\tau_m].
\end{equation}
\end{lem}

\begin{proof}
Suppose that $V(\tau_0)\geq1$
for some $\tau_0\in[\tau_-,\tau_m]$.
At any point where $V=1$, the first equation
in \eqref{eq:Vbix} gives
\[
    \dot V=K^2>0,
\]
where the strict inequality follows from \eqref{eq:strict-K}. Thus $V\geq1$ is forward invariant and hence
\begin{align}\label{eq:V-greater-one}
    V\geq1\qquad\text{on }[\tau_m,\tau_+].
\end{align}

Let $Y_m:=Y(\tau_m)$. Then $Y_m>0$ since $Y=1-S>0$ by \eqref{eq:bix-positivity}. By Lemma~\ref{lem:n1}, for every $u\in(Y_m,1)$,
there exist unique points
\[
    \tau_L(u)\in(\tau_-,\tau_m),\qquad
    \tau_R(u)\in(\tau_m,\tau_+)
\]
such that
\[
    Y(\tau_L(u))=Y(\tau_R(u))=u.
\]
We define
\[
\begin{aligned}
    v_-(u)&=-\dot Y(\tau_L(u)),\qquad
    v_+(u)=\dot Y(\tau_R(u)),\\
    V_-(u)&=V(\tau_L(u)),\qquad
    V_+(u)=V(\tau_R(u)).
\end{aligned}
\]
In particular, $v_-,v_+>0$ on $(Y_m,1)$.
By the second equation in \eqref{eq:YBode},
we obtain
\begin{align*}
    \frac{dv_-}{du}
    &=-2V_-+\frac{8u}{v_-},\\
    \frac{dv_+}{du}
    &=2V_++\frac{8u}{v_+}.
\end{align*}
Let $Z=v_+^2-v_-^2$. Then
\[
    \frac{dZ}{du}=4(V_+v_++V_-v_-).
\]
Since $Z=(v_+-v_-)(v_++v_-)$, we have
\begin{align}\label{eq:dZ-positive}
    \frac{dZ}{du}-\frac{4Z}{v_++v_-}
    =4\big((V_+-1)v_+ +(V_-+1)v_-\big)>0\quad\text{on}~(Y_m,1),
\end{align}
where the last inequality follows from
$V_+\geq1$ and \eqref{eq:bix-V-lower}.

We next examine the behavior of the coefficient
$4/(v_++v_-)$ near $u=Y_m$.
Since $\dot Y(\tau_m)=0$ and
$\ddot Y(\tau_m)=8Y_m$, Taylor expansion gives
\[
    Y(\tau)=Y_m+4Y_m(\tau-\tau_m)^2
             +O(|\tau-\tau_m|^3).
\]
Consequently,
\[
    v_\pm(u)=4\sqrt{Y_m(u-Y_m)}+O(u-Y_m).
\]
It follows that $4/(v_++v_-)$ is integrable
near $u=Y_m$. Let $\rho$ be the positive integrating factor defined by
\[
    \rho(u)=\exp\left(
    -\int_{Y_m}^u\frac4{v_+(t)+v_-(t)}\,dt
    \right).
\]
Then from \eqref{eq:dZ-positive} we can get
\[
    \frac{d}{du}(\rho Z)>0
    \qquad\text{on }(Y_m,1).
\]
Since $v_\pm\to0$ as $u\to Y_m$,
we have $Z(Y_m)=0$. Therefore,
\[
    \rho(1)Z(1)>0.
\]
On the other hand, by \eqref{eq:YB-limits}
and $\dot Y=-2\nu$, we have
\[
    v_-(1)=v_+(1)=2n,
\]
which implies that $Z(1)=0$.
This contradiction proves \eqref{eq:Vbranch}.
\end{proof}

We are now in a position to prove the main
result of this subsection.

\begin{prop}\label{prop:R5}
Let $(M^4,g,f)$ be a compact shrinking gradient
Ricci soliton with the biaxial metric
\eqref{eq:biaxial}, the boundary conditions of
case $\mathrm{R5}$ in Table~\ref{tab:compact},
and nonconstant invariant potential.

Then both bolts have collapsing speed one.
Moreover, in the orientation $h>0$, we have
$bb'=a$ on $(0,T)$.
\end{prop}

\begin{proof}
After rescaling the metric, we may assume that
$\lambda=1$ in \eqref{eq:soliton}.
By Lemma~\ref{lem:sign}, we may orient the
geodesic so that $h>0$ on $(0,T)$.
We label the orbit directions so that $a$
collapses at both bolts, and let the variables
be defined as in \eqref{eq:bixvars}
and \eqref{eq:YB}.

By Lemma~\ref{lem:n1}, both collapsing speeds
are equal to one. We have the following claim.
\begin{claim}\label{claim:sign-vartheta}
    $\vartheta\geq-1$ on $(0,T)$.
\end{claim}

\begin{proof}[Proof of Claim~\ref{claim:sign-vartheta}]
    Suppose that $\vartheta<-1$ somewhere. Since $\vartheta$ extends continuously to both endpoints by \eqref{eq:bixbolt}--\eqref{eq:bixboltR}, it attains a global minimum less than $-1$ at some point $\tau_c\in[\tau_-,\tau_+]$.

At this point, since $K>0$ by \eqref{eq:strict-K}, we have
\[
    V(\tau_c)=K(\tau_c)-\vartheta(\tau_c)>1.
\]
By Lemma~\ref{lem:Vbranch}, it follows that
$\tau_c>\tau_m$.
In particular, $\tau_c$ is not the left endpoint.

If $\tau_c=\tau_+$, then by
\eqref{eq:bix-theta-end}, we have
\[
    \dot\vartheta(\tau_+)
    =\vartheta(\tau_+)^2-1>0,
\]
which contradicts the fact that $\vartheta$
attains its minimum at the right endpoint. Therefore, $\tau_c\in(\tau_m,\tau_+)$ and
\[
    \dot\vartheta(\tau_c)=0,\qquad
    \ddot\vartheta(\tau_c)\geq0.
\]
By \eqref{eq:YBode} and \eqref{eq:Y-monotonicity}, we have
$\nu(\tau_c)=-\dot Y(\tau_c)/2<0$.
Evaluating \eqref{eq:thetaode} at $\tau_c$,
we obtain
\[
    0\leq\ddot\vartheta
    =2(2\nu/S+\vartheta)(\vartheta^2-1)<0,
\]
a contradiction.
Thus $\vartheta\geq-1$ on $(0,T)$.
\end{proof}

By Lemma~\ref{lem:thetaalternatives}, we conclude
that either $\vartheta\equiv1$ or
$\vartheta\equiv-1$.
However, if $\vartheta\equiv-1$, then by the definition of $V$ in \eqref{eq:bixvars} we can get $V=K+1>1$ on $(0,T)$, contradicting \eqref{eq:Vbranch}.
Therefore, $\vartheta\equiv1$, or equivalently, which implies that $bb'=a$ on $(0,T)$ by the definition of $\vartheta$ in \eqref{eq:bixvars}.
\end{proof}

\subsection{One fixed point and one bolt}

In this subsection, we consider case $\mathrm{R4}$
in Table~\ref{tab:compact}, where one singular
orbit is a fixed point and the other is a
speed-one bolt.
We will show that any shrinking gradient Ricci
soliton with these boundary conditions and
nonconstant potential satisfies either
$bb'=a$ or $bb'=-a$ on $(0,T)$.

As before, we choose the orientation such that $h>0$ on $(0,T)$. We first establish a sign property of $\nu$
depending on the position of the fixed point.

By \eqref{eq:Qeq}, we have
\begin{equation}\label{eq:Qflux}
    (e^{-f}b^3Q')'
    =4e^{-f}bQ(Q^2-1)<0,
\end{equation}
where the last inequality follows from \eqref{eq:bix-positivity}.
By \eqref{eq:bix-fixed-smooth}, $(a/b)'=O(r)$ near the fixed point. Hence,
\[
    \lim_{r\to0}e^{-f}b^3Q'=0.
\]
Integrating \eqref{eq:Qflux} from the fixed point,
we obtain
\begin{equation}\label{eq:bix-nu-sign}
\begin{cases}
    \nu<0 &\text{if the fixed point is on the left},\\
    \nu>0 &\text{if the fixed point is on the right},
\end{cases}
\end{equation}
on the entire regular interval.

We first consider the case where the fixed point
is on the left.

\begin{lem}\label{lem:leftfixed}
Let $(M^4,g,f)$ be a compact simply connected
cohomogeneity one shrinking gradient Ricci soliton
with $\lambda=1$, invariant potential and biaxial
metric \eqref{eq:biaxial}.
Suppose that the boundary conditions are those
of case $\mathrm{R4}$ in Table~\ref{tab:compact}
with a fixed point at $s=0$ and a speed-one bolt
at $s=T$, where $a$ is the collapsing coefficient.
If $h>0$ on $(0,T)$, then $\vartheta\equiv1$.
\end{lem}

\begin{proof}
By \eqref{eq:bix-nu-sign}, we have $\nu<0$
on $(0,T)$. Moreover,
\eqref{eq:bix-fixed-smooth} and the definition
of $\vartheta$ imply that $\vartheta(0)=1$.

Suppose that $\vartheta<-1$ somewhere.
Since $\vartheta$ extends continuously to
both endpoints, it attains a minimum less
than $-1$ at some point $s_c\in[0,T]$.
Clearly, $s_c\neq0$ by $\vartheta(0)=1$.
Moreover, if $s_c=T$, then \eqref{eq:bix-theta-end} gives us that
\[
    \lim_{s\uparrow T}\dot\vartheta
    =\vartheta(T)^2-1>0,
\]
which contradicts the minimality of
$\vartheta(T)$. Thus $s_c\in(0,T)$ and at this point,
\[
    \dot\vartheta=0,\qquad
    \ddot\vartheta\geq0.
\]
By \eqref{eq:thetaode}, we obtain
\[
    0\leq\ddot\vartheta
    =2(2\nu/S+\vartheta)(\vartheta^2-1)<0,
\]
which is a contradiction. Therefore, $\vartheta\geq-1$ on $(0,T)$.

By Lemma~\ref{lem:thetaalternatives},
we have $\vartheta\equiv1$ or
$\vartheta\equiv-1$.
Since $\vartheta(0)=1$, this implies that $\vartheta\equiv 1$. 
\end{proof}

We now consider the case where the speed-one
bolt is on the left and the fixed point is
on the right, still in the orientation $h>0$.
We choose $\tau=0$ at the left bolt.

Near the right fixed point, let $r=T-s$.
By \eqref{eq:bix-fixed-smooth} and
\eqref{eq:generalend}, we have
\[
    a,b=r+O(r^3),\qquad
    b'=-1+O(r^2),\qquad h=O(r).
\]
It follows from \eqref{eq:bixvars} that
\begin{align*}
    z=\frac1r+O(r),\qquad
    \vartheta=-1+O(r^2),\qquad
    K=O(r^2).
\end{align*}
Since $d\tau=z\,ds$, we obtain
$\tau=-\log r+O(1)$ as $r\to0$.
Thus $\tau$ ranges over $[0,\infty)$.

By \eqref{eq:bixbolt}, \eqref{eq:bix-nu-sign}
and the above expansions, we have
\begin{equation}\label{eq:fixedend}
\begin{gathered}
    S(0)=0,\qquad \nu(0)=1,\\
    \lim_{\tau\to\infty}S(\tau)=1,\qquad
    \nu(\tau)>0\quad\text{for }\tau>0,\\
    \lim_{\tau\to\infty}\vartheta(\tau)=-1,
    \qquad \lim_{\tau\to\infty}K(\tau)=0.
\end{gathered}
\end{equation}

We derive several estimates from these endpoint
conditions, adapting the comparison functions
of \cite{DRT} to a finite-distance fixed point.

\begin{lem}\label{lem:Bbound}
Let $(M^4,g,f)$ be a compact simply connected
cohomogeneity one shrinking gradient Ricci soliton
with $\lambda=1$ and invariant potential and biaxial
metric \eqref{eq:biaxial}. Suppose that the boundary conditions are those of case $\mathrm{R4}$ in Table~\ref{tab:compact} with a speed-one bolt at $s=0$, where $a$ collapses and a fixed point at $s=T$.
Assume further that $h>0$ on $(0,T)$.

Let the variables be defined as in
\eqref{eq:bixvars} and \eqref{eq:YB} with
$\tau=0$ at the left bolt. Then
\begin{equation}\label{eq:Bbound}
    V(0)<1,\qquad
    0<B(\tau)<1
    \quad\text{for all }\tau\in(0,\infty).
\end{equation}
\end{lem}

\begin{proof}
By \eqref{eq:YB} and \eqref{eq:fixedend},
we have $B(0)=1$.
We first show that the solution cannot enter
the region
\[
    \mathcal D=\{V\geq1,\ B\geq1\}.
\]
For each finite $\tau\geq0$ we have $K=b^2c/2>0$ by
\eqref{eq:bix-positivity} and \eqref{eq:bixbolt}. Thus on the boundary $V=1$ with $B\geq1$,
\eqref{eq:Vbix} gives
\begin{align}\label{eq:contact-V}
    \dot V=K^2>0.
\end{align}
On the boundary $B=1$ with $V\geq1$, \eqref{eq:YBode} gives
\begin{align}\label{eq:contact-B}
    \dot B=2(V-1)\geq0.
\end{align}
Hence, $\mathcal D$ is forward invariant.

Suppose that $(V(\tau_0),B(\tau_0))\in\mathcal D$
for some finite $\tau_0\geq0$.
By \eqref{eq:contact-V}, $V>1$ for all $\tau>\tau_0$. Hence the
inequality in \eqref{eq:contact-B} is strict at any subsequent contact
with $B=1$. This shows that $B>1$ for all $\tau>\tau_0$. Now \eqref{eq:YBode} implies that
\begin{align}\label{eq:inode-B}
    \dot B
    =2(B^2+VB-2)
    \geq2(B-1)(B+2).
\end{align}
For any $\tau_1>\tau_0$, we have
\[
        \int_{B(\tau_1)}^{\infty}
    \frac{dt}{2(t-1)(t+2)}<\infty.
\]
 Thus \eqref{eq:inode-B} would force $B$ to become unbounded in
finite time. This is impossible since $1-S$ has a positive minimum
and $\nu$ is bounded on every compact subinterval of $[0,\infty)$.
Therefore, the solution cannot enter $\mathcal D$. Since $B(0)=1$,
we have $V(0)<1$.
Consequently, by \eqref{eq:YBode},
\[
    \dot B(0)=2(V(0)-1)<0.
\]
Hence, $B<1$ for all sufficiently small $\tau>0$.

If $B$ returns to $1$ at some positive finite
time, let $\tau_2$ be its first return time.
Then $B(\tau_2)=1$ and $\dot B(\tau_2)\geq0$.
By \eqref{eq:YBode}, this implies
$V(\tau_2)\geq1$, contradicting the fact
that the solution cannot enter $\mathcal D$.
Thus $B<1$ on $(0,\infty)$.
The lower bound $B>0$ follows from
$B=\nu/(1-S)$, $\nu>0$ by \eqref{eq:fixedend},
and $0<S<1$ by \eqref{eq:bix-positivity}.
\end{proof}

The following estimate gives a lower bound
for $S$ in terms of the transformed time
variable $\tau$.

\begin{lem}\label{lem:Sbar}
Under the hypotheses and notation of
Lemma~\ref{lem:Bbound}, we have
\begin{equation}\label{eq:Sbar}
    S(\tau)>
    \frac{3-2 e^{-2\tau}-e^{-4\tau}}5
    \quad\text{for all }\tau>0.
\end{equation}
\end{lem}

\begin{proof}
By Lemma~\ref{lem:thetaalternatives},
we have $\vartheta\leq1$.
Using $V=K-\vartheta$ and \eqref{eq:Vbix},
we obtain
\[
    \dot V-2(V+1)
    =-(1-\vartheta)(2K+1-\vartheta)\leq0.
\]
Together with $V(0)<1$ from
Lemma~\ref{lem:Bbound}, this implies that
\[
    V(\tau)<2 e^{2\tau}-1=:\overline V(\tau)
    \qquad\text{for all }\tau\geq0.
\]
Let
\[
        \overline Y(\tau)=\frac{2+2\mathrm{e}^{-2\tau}+\mathrm{e}^{-4\tau}}5.
\]

A direct calculation gives $\ddot{\overline Y}-2\overline V\,\dot{\overline Y}-8\overline Y=0$.
For $Y$ itself, \eqref{eq:YBode} and $\dot Y=-2\nu<0$ give
\begin{align}\label{eq:strict-Y}
    \ddot Y-2\overline V\dot Y-8Y=2(V-\overline V)\dot Y>0.
\end{align}
By \eqref{eq:fixedend},
\begin{align*}
    (Y-\overline Y)(0)=0,\qquad \lim_{\tau\to\infty}(Y-\overline Y)=-\frac{2}{5}.
\end{align*}
If $(Y-\overline Y)(s_0)\geq 0$ for some $s_0\in (0,+\infty)$, then there exists $s_1\in (0,+\infty)$ such that
\begin{align*}
    0\leq (Y-\overline Y)(s_1)=\max_{s\in (0,+\infty)} (Y-\overline Y).
\end{align*}
At $s_1$ we have $\dot Y=\dot{\overline Y}$, $\ddot Y\leq\ddot{\overline Y}$
and $Y\geq\overline Y$, contradicting the strict inequality \eqref{eq:strict-Y}.
Thus $Y<\overline Y$ on $(0,\infty)$, which proves \eqref{eq:Sbar}.

\end{proof}

We next show that if $w=1+\vartheta$ changes
sign, then its first zero cannot occur before
$S$ reaches a certain positive value.

\begin{lem}\label{lem:crossingS}
Under the hypotheses and notation of
Lemma~\ref{lem:Bbound}, if $w=1+\vartheta$ takes both positive and negative
values on $(0,\infty)$, then $w(0)>0$ and its first zero $\tau_*\in(0,\infty)$ satisfies
\begin{equation}\label{eq:firstzero}
    \tau_*>\frac12\log2,\qquad
    S(\tau_*)>\frac7{20}.
\end{equation}
\end{lem}

\begin{proof}
By \eqref{eq:bixbolt}, $\vartheta$ and $c$ extend
continuously to the left bolt at $\tau=0$ with $c(0)>0$. Since $b(0)>0$, we have $K(0)>0$. Combining this with Lemma~\ref{lem:Bbound}, we obtain
\[
    0<K(0)=V(0)+\vartheta(0)<1+\vartheta(0).
\]
Moreover, Lemma~\ref{lem:thetaalternatives} gives
$\vartheta(0)\leq1$. Consequently,
\[
    -1<\vartheta(0)\leq1,\qquad w(0)>0.
\]
Since $w$ is continuous and takes negative values
somewhere, there exists a first zero $\tau_*>0$.
By the choice of $\tau_*$ and
Lemma~\ref{lem:thetaalternatives},
\begin{align}\label{eq:vartheta-pm1}
    -1<\vartheta<1
    \qquad\text{on }(0,\tau_*).
\end{align}

By \eqref{eq:thetaflux}, we have $\dot\Phi=\Phi'/z<0$
on $(0,\tau_*)$. Since $\Phi(0)=0$ by
\eqref{eq:bix-flux-limits}, it follows that $\Phi<0$
and hence
\begin{align}\label{eq:dot-c-sign}
    \dot c<0\qquad \text{on} ~(0,\tau_*)
\end{align}
By \eqref{eq:Vbix}, we obtain
\[
    \dot\vartheta<\vartheta^2-1<0.
\]
Since $K=b^2c/2$ and $\dot b/b=\vartheta$, we have
\begin{align}\label{eq:dotK-ratio-K}
    \frac{\dot K}{K}
    =2\vartheta+\frac{\dot c}{c}<2\quad\text{on}~(0,\tau_*),
\end{align}
where we have used \eqref{eq:vartheta-pm1} and \eqref{eq:dot-c-sign} in the last inequality. Combining \eqref{eq:dotK-ratio-K} with $K(0)<1+\vartheta(0)$ implies
\begin{align}\label{eq:K-less-k}
    K(\tau)<k(\tau):=(1+\vartheta(0))e^{2\tau}\qquad\text{on}~(0,\tau_*).
\end{align}

To estimate the first zero of $w$, define
\[
    m=-\frac{\dot w}{w}
    \qquad\text{on }[0,\tau_*).
\]
Since $\dot\vartheta<\vartheta^2-1$, we have
\begin{align}\label{eq:m-vartheta}
    m>1-\vartheta>0
    \qquad\text{on }(0,\tau_*).
\end{align}
Moreover, by \eqref{eq:bix-theta-end},
\begin{align}\label{eq:one-sidelimit-m}
    m(0)
    =-\frac{\vartheta(0)^2-1}{1+\vartheta(0)}
    =1-\vartheta(0).
\end{align}
By \eqref{eq:thetaode}, we can compute that $m$ satisfies
\begin{align*}
    \dot m=m^2+2Km+2\vartheta(1-\vartheta)-4\frac{\nu}{S}\big(m-(1-\vartheta)\big).
\end{align*}
By \eqref{eq:fixedend} and \eqref{eq:m-vartheta},
\begin{align}\label{eq:negative-nuS}
    -4\frac{\nu}{S}\big(m-(1-\vartheta)\big)<0\qquad\text{on}~(0,\tau_*).
\end{align}
Using \eqref{eq:negative-nuS}, $\vartheta(1-\vartheta)\leq 1-\vartheta<m$ and \eqref{eq:K-less-k}, we obtain
\begin{align}\label{eq:ineq-diff-m}
    \dot m\leq m^2+2(k+1)m\qquad\text{on}~(0,\tau_*).
\end{align}
Since $\dot k=2k$,
\begin{align}\label{eq:ineq-m-ratio-k}
    \frac{d}{d\tau}\left(\frac{m}{m+2k}\right)
    =\frac{2k(\dot m-2m)}{(m+2k)^2}
    \leq 2k\,\frac{m}{m+2k}.
\end{align}
Therefore, we can integrate the inequality \eqref{eq:ineq-m-ratio-k} from $\varepsilon$ to
$\tau$ and let $\varepsilon\to0$ while using the one-sided limit of $m$ computed in \eqref{eq:one-sidelimit-m} to get
\begin{equation}\label{eq:riccatibound}
    \frac{m(\tau)}{m(\tau)+2k(\tau)}
    \leq \frac{1-\vartheta(0)}{3+\vartheta(0)}
    \exp\big((1+\vartheta(0))(\mathrm{e}^{2\tau}-1)\big).
\end{equation}
If $\vartheta(0)=1$, this contradicts $m>0$. Otherwise
$-1<\vartheta(0)<1$, and
\[
    \log\frac{3+\vartheta(0)}{1-\vartheta(0)}
    =2\operatorname{arctanh}\left(\frac{1+\vartheta(0)}2\right)
    >1+\vartheta(0).
\]
If $\tau_*\leq\tfrac12\log2$, then
\begin{align*}
    \frac{1-\vartheta(0)}{3+\vartheta(0)}
    \exp\big((1+\vartheta(0))(\mathrm{e}^{2\tau}-1)\big)<1 \qquad\text{on}~[0,\tau_*).
\end{align*}
Combining this with the boundedness of $k$ in \eqref{eq:K-less-k}, we can use \eqref{eq:riccatibound} to get $m$ is bounded on $(0,\tau_*)$. This implies that
\[
    w(\tau)=w(0)\exp\left(-\int_0^\tau m(t)\,dt\right)
\]
has a positive limit at $\tau_*$, contradicting $w(\tau_*)=0$.
Hence, $\tau_*>\tfrac12\log2$.

Finally, by \eqref{eq:Sbar}, we obtain
\[
    S(\tau_*)>
    \frac{3-1-1/4}{5}
    =\frac7{20}.
\]
This proves \eqref{eq:firstzero}.
\end{proof}

We now introduce a positive comparison function
for the equation satisfied by $w$ on the region
where $S>1/3$.

\begin{lem}\label{lem:fixedbarrier}
Under the hypotheses and notation of
Lemma~\ref{lem:Bbound}, we define a differential
operator $\mathscr M$ and a smooth function $\psi$ by
\[
    \mathscr M
    =\partial_\tau^2
     +(4\eta-2K)\partial_\tau
     +2(2\eta+\vartheta)(1-\vartheta).
\]
\[
    \psi(S)=\frac{(3S-1)^{1/3}}{\sqrt S},
    \qquad S>\frac13.
\]
If $\tau\in(0,\infty)$ satisfies
\[
    \frac13<S(\tau)<1,\qquad
    0<\nu(\tau)<1-S(\tau),\qquad
    w(\tau)<0,
\]
then we have
\[
    \mathscr M\psi(\tau)<0,
\]
where $\mathscr M$ acts on the function
$\tau\mapsto\psi(S(\tau))$.
\end{lem}

\begin{proof}
The inequality follows from the algebraic
calculation in Appendix~\ref{app:comparison}.
The calculation uses only \eqref{eq:Snubix},
the identity $V=K-\vartheta$, and the
pointwise inequalities in the statement.
\end{proof}

Combining the above estimates with
Lemma~\ref{lem:thetaalternatives}, we obtain
the main result of this subsection.

\begin{prop}\label{prop:R4}
Let $(M^4,g,f)$ be a compact shrinking gradient
Ricci soliton with the biaxial metric
\eqref{eq:biaxial}, the boundary conditions of
case $\mathrm{R4}$ in Table~\ref{tab:compact},
and nonconstant invariant potential.
Then either $bb'=a$ or $bb'=-a$ on the
entire regular interval.
\end{prop}

\begin{proof}
After rescaling the metric, we may assume that
$\lambda=1$ in \eqref{eq:soliton}.
By Lemma~\ref{lem:sign}, we may orient the
geodesic so that $h>0$ on $(0,T)$.
We label the orbit directions so that $a$
is the collapsing coefficient at the speed-one
bolt and let the variables be defined as in
\eqref{eq:bixvars} and \eqref{eq:YB}.

If the fixed point is on the left and the
bolt is on the right, then
Lemma~\ref{lem:leftfixed} gives
$\vartheta\equiv1$.

Suppose now that the bolt is on the left
and the fixed point is on the right.
By Lemma~\ref{lem:thetaalternatives}, it
suffices to exclude the possibility that
$w=1+\vartheta$ takes both positive and
negative values on $(0,\infty)$.

Suppose that $w$ takes both
signs. Let $\tau_*$ be its first zero.
By Lemma~\ref{lem:crossingS}, we have
\[
    S(\tau_*)>\frac7{20}>\frac13.
\]
Since $\dot S=2\nu>0$ by \eqref{eq:Snubix}
and \eqref{eq:fixedend}, we obtain
\[
    \frac13<S(\tau)<1
    \qquad\text{for all }\tau\geq\tau_*.
\]
Moreover, Lemma~\ref{lem:Bbound}
and the definition of $B$ in \eqref{eq:YB} imply that
\[
    0<\nu<1-S\qquad\text{on }(0,\infty).
\]
Let $\mathscr M$ and $\psi$ be defined as
in Lemma~\ref{lem:fixedbarrier}.
Since $w=1+\vartheta$,
\[
    \vartheta^2-1=-(1-\vartheta)w.
\]
 Then equation \eqref{eq:thetaode} can be written as
\[
    \mathscr Mw=0.
\]
Now we consider the function
\[
    v=\frac{w}{\psi}
    \qquad\text{on }[\tau_*,\infty).
\]
By the definition of $\tau_*$, we have
$v(\tau_*)=0$.
Moreover, by \eqref{eq:fixedend},
\[
    \lim_{\tau\to\infty}w(\tau)=0,\qquad
    \lim_{\tau\to\infty}\psi(S(\tau))=2^{1/3}.
\]
Consequently,
\[
    \lim_{\tau\to\infty}v(\tau)=0.
\]

Since $w$ takes negative values and $w>0$
before its first zero, the function $v$
attains a negative minimum at some finite
point $\tau_c>\tau_*$.
At this point, we have
\begin{align}\label{eq:signs-v}
    v<0,\qquad \dot v=0,\qquad \ddot v\geq0.
\end{align}
In particular, $w=\psi v<0$ at $\tau_c$.
Thus all the pointwise assumptions of
Lemma~\ref{lem:fixedbarrier} are satisfied.
Hence, $\mathscr M\psi<0$ at $\tau_c$. On the other hand, if we evaluating $\mathscr Mw=\mathscr M(\psi v)=0$ at $\tau_c$ while using \eqref{eq:signs-v}, then
\[
    0=\psi\ddot v+v\mathscr M\psi>0,
\]
which is a contradiction. Therefore, $w$ cannot take both signs. By Lemma~\ref{lem:thetaalternatives},
we conclude that either $\vartheta\equiv1$
or $\vartheta\equiv-1$, which is equivalent
to $bb'=a$ or $bb'=-a$ on $(0,T)$.
\end{proof}

\section{Proof of Theorem \ref{thm:compact}}

In this section, we complete the compact
classification by showing that the remaining
non-Einstein solitons in cases $\mathrm{R4}$
and $\mathrm{R5}$ are K\"ahler.

\begin{lem}\label{lem:kahler}
Let $(M^4,g,f)$ be a compact simply connected
cohomogeneity one shrinking gradient Ricci soliton
with biaxial metric \eqref{eq:biaxial}.
Suppose that the boundary conditions are those
of case $\mathrm{R4}$ or $\mathrm{R5}$ in
Table~\ref{tab:compact} with $a$ collapsing at
the bolt or at both bolts. Moreover, we assume that each bolt
has collapsing speed one. If either $bb'=a$ or $bb'=-a$ holds on $(0,T)$, then $g$ is K\"ahler.
\end{lem}

\begin{proof}
After reversing the normal geodesic if necessary,
we may assume that $bb'=a$ on $(0,T)$.
Since each bolt has collapsing speed one,
the reduced $\mathrm{SU}(2)$ action has trivial
principal isotropy and the regular part
$M_{\mathrm{reg}}$ is diffeomorphic to
$(0,T)\times\mathrm{SU}(2)$.

On $M_{\mathrm{reg}}$, we consider the compatible
almost complex structure $\mathcal J$ whose
$(1,0)$-forms are spanned by
\begin{align}\label{eq:two-forms-J}
    ds-\mathrm{i}a\sigma_1,\qquad
    b(\sigma_2+\mathrm{i}\sigma_3).
\end{align}
By the structure equations
$d\sigma_i=-2\sigma_j\wedge\sigma_k$
for cyclic indices, the exterior derivatives
of the forms in \eqref{eq:two-forms-J} have no $(0,2)$-components. This implies that $\mathcal J$ is integrable. By a direct computation, we can see the associated fundamental form of $\mathcal J$ is
\[
    \omega=-a\,ds\wedge\sigma_1
           +b^2\sigma_2\wedge\sigma_3.
\]
Moreover,
\[
    d\omega
    =2(bb'-a)\,ds\wedge\sigma_2\wedge\sigma_3=0.
\]
Hence, $g$ is K\"ahler on $M_{\mathrm{reg}}$~(see also \cite[Remark~3.7]{Donovan}).

In particular, $\omega$ is parallel and has
constant norm on $M_{\mathrm{reg}}$.
Since the singular orbits have codimension
at least two, integration by parts outside
shrinking tubular neighborhoods of the
singular orbits gives $\nabla\omega=0$
in the distributional sense on $M$.
By elliptic regularity applied to
$\nabla^*\nabla\omega=0$, the form $\omega$
extends smoothly and remains parallel on $M$.
By continuity, the associated complex structure
extends to a compatible parallel complex
structure on $M$. Therefore, $g$ is K\"ahler on $M$.
\end{proof}

\begin{prop}\label{prop:identification}
Let $(M^4,g,f)$ be a connected compact shrinking
gradient Ricci soliton without boundary admitting
an isometric cohomogeneity one action.
If $M$ is diffeomorphic to $\mathbb{CP}^2$,
then $g$ is Einstein.
If $M$ is diffeomorphic to
$\mathbb{CP}^2\#\overline{\mathbb{CP}}{}^2$
and $f$ is nonconstant, then $g$ is isometric,
up to scaling, to the Koiso--Cao metric.
\end{prop}

\begin{proof}
After rescaling the metric, we may assume that
$\lambda=1$ in \eqref{eq:soliton}. If $f$ is constant, then the soliton equation \eqref{eq:soliton} reduces $g$ to an Einstein metric. Then by the classification
of compact four-dimensional cohomogeneity one
Einstein metrics \cite{Broder,Donovan2},
$g$ is the round metric on $S^4$, the product of round metrics of equal radius on $S^2\times S^2$, the
Fubini--Study metric, or the Page metric up to scaling.

Now we suppose that $f$ is nonconstant.
By Lemmas~\ref{lem:lift} and
\ref{lem:compact-reduction}, we may assume
that $f$ is invariant and that the boundary
conditions are among those listed in
Table~\ref{tab:compact}. In particular, $M$ is diffeomorophic to $\mathbb {CP}^2$ or $\mathbb{CP}^2\#\overline{\mathbb{CP}}{}^2$.

By Propositions~\ref{prop:R2} and \ref{prop:R6},
only cases $\mathrm{R4}$ and $\mathrm{R5}$
can occur. In these two cases, Lemma~\ref{lem:compactorder} shows that the metric
takes the biaxial form \eqref{eq:biaxial}.
Moreover, Propositions~\ref{prop:R4}
and \ref{prop:R5} imply that each bolt has
collapsing speed one and that $bb'=\pm a$
on $(0,T)$. Then from Lemma~\ref{lem:kahler} we know the metric $g$ is K\"ahler with respect to a compatible
complex structure $\mathcal J$ on $M$. Since $\Ric$ and $g$ are $\mathcal J$-invariant,
\eqref{eq:soliton} implies that $\nabla^2f$
is also $\mathcal J$-invariant.
Consequently, $\nabla f$ is real holomorphic
and $(M,g,\mathcal J,f)$ is a shrinking
K\"ahler--Ricci soliton.

By the classification of compact shrinking
K\"ahler--Ricci solitons in complex dimension two
(see \cite[Theorem~1.1 and the subsequent discussion]
{LiWang}), the only non-Einstein examples on $\mathbb{CP}^2$ or $\mathbb{CP}^2\#\overline{\mathbb{CP}}{}^2$ is the Koiso--Cao soliton on
$\mathbb{CP}^2\#\overline{\mathbb{CP}}{}^2$ up to scaling. 
\end{proof}

\section{Noncompact shrinking Ricci solitons}

In this section, we prove
Theorems~\ref{thm:noncompact} and \ref{thm:AC}.
We first establish estimates at infinity and use
them to improve the symmetry of noncompact
cohomogeneity one shrinking Ricci solitons.
The classification then follows from \cite{DRT}.
As an application, we classify asymptotically
conical shrinkers with homogeneous links.

Throughout this section, we keep $\lambda>0$
arbitrary in \eqref{eq:soliton}.
By Lemma~\ref{lem:lift}, in classifying the
universal Riemannian cover, we may assume that
$(M^4,g,f)$ is a complete simply connected
noncompact shrinking gradient Ricci soliton
admitting an effective isometric cohomogeneity
one action by a compact connected Lie group
preserving $f$.

By the classification result of Donovan
\cite[Theorem~2.14 and Table~3]{Donovan},
it suffices to consider the following cases.

\begin{lem}\label{lem:noncompactactions}
Let $M$ be a simply connected noncompact
four-manifold admitting an effective
cohomogeneity one action by a compact
connected Lie group.
After reducing the acting group without changing
its orbits and passing to a covering group
if necessary, the possible actions are listed
in Table~\ref{tab:noncompact}.
\end{lem}

\begin{table}[ht]
\centering
\small
\begin{tabular}{@{}llll@{}}
\toprule
Manifold & Acting group & Orbit space
    & Singular orbit\\
\midrule
$S^3\times\mathbb R$
    & $\mathrm{SU}(2)$ & $\mathbb R$ & None\\
$S^2\times\mathbb R^2$
    & $\mathrm{SO}(3)\times\mathrm{SO}(2)$
    & $[0,\infty)$ & $S^2$\\
$\mathbb R^4$
    & $\mathrm{SU}(2)$ & $[0,\infty)$ & Point\\
$\mathcal O(-n)$
    & $\mathrm{SU}(2)$ & $[0,\infty)$ & $S^2$\\
\bottomrule
\end{tabular}
\caption{Reduced noncompact cohomogeneity one actions.}
\label{tab:noncompact}
\end{table}

On $S^2\times\mathbb R^2$, the group
$\mathrm{SO}(3)\times\mathrm{SO}(2)$ acts by
the standard product action.
In the last row of Table~\ref{tab:noncompact},
$\mathcal O(-n)$ denotes the total space of the
complex line bundle of degree $-n$ over
$\mathbb{CP}^1$, where $n\geq1$ after a suitable
choice of orientation.
The group diagram is given by
\begin{equation}\label{eq:noncompact-diagram}
    \mathbb Z_n\subset T_0\subset\mathrm{SU}(2),
    \qquad T_0\simeq\mathrm U(1),
\end{equation}
where $\mathbb Z_n$ and $T_0$ are the principal
and singular isotropy subgroups, respectively.

Let $I$ denote the interior of the orbit space.
As in \eqref{eq:generalmetric}, we use the
arclength coordinate $s$ on $I$, with $s=0$
at the singular orbit if there is one.

For the $\mathrm{SU}(2)$-actions, the metric
takes the diagonal form \eqref{eq:diag}.
For the product action on $S^2\times\mathbb R^2$,
the metric takes the doubly warped product form
\begin{equation}\label{eq:product}
    g=ds^2+a(s)^2d\theta^2+b(s)^2g_{S^2},
\end{equation}
where $\theta$ has period $2\pi$ and $g_{S^2}$
is the unit round metric
(cf.~\cite[Remark~3.4]{Donovan}).

Let $h,H,\cS,\xi,\mu$ be defined as in
\eqref{eq:notations}.
For the metric \eqref{eq:diag}, the eigenvalues
of $L_s$ are $a_i'/a_i$, while for
\eqref{eq:product}, they are $a'/a$, $b'/b$
and $b'/b$.
The orbit volume density $J$ is normalized by
\[
    J=
    \begin{cases}
        a_1a_2a_3, & \text{for \eqref{eq:diag}},\\
        ab^2, & \text{for \eqref{eq:product}}.
    \end{cases}
\]
In this section, we use the notation
$A=h-H=-\xi$.
By \eqref{eq:logmu} and \eqref{eq:xi}, we have
\begin{equation}\label{eq:infinityA}
    A'=\lambda+\cS,\qquad
    (\log\mu)'=-A.
\end{equation}
Moreover, by \eqref{eq:weightedh},
\[
    -(\mu h')'+\cS\mu h=\lambda\mu h.
\]

\subsection{Estimates along a complete ray}

We first establish some estimates along a complete
ray, which will be used in the comparison of
the orbit coefficients.

By the result of Chen \cite{Chen}, the scalar
curvature of a complete shrinking gradient Ricci
soliton is nonnegative.
The potential growth estimates of Cao and Zhou
\cite[Theorem~1.1]{CZ} give
\begin{equation}\label{eq:potentialgrowth}
\begin{aligned}
    \frac{\lambda}{2}(d(o,x)-C)_+^2-C
    \leq f(x)\leq\frac{\lambda}{2}(d(o,x)+C)^2+C,
\end{aligned}
\end{equation}
for a fixed point $o$ and a suitable constant
$C>0$.
In particular, $f$ is proper and attains
its minimum.
By \eqref{eq:solitonids} and
\eqref{eq:potentialgrowth}, increasing $C$
if necessary, we have
\begin{equation}\label{eq:gradientgrowth}
    |\nabla f|(x)\leq\lambda d(o,x)+C.
\end{equation}

We need the following estimates at infinity,
which are a version of \cite[Lemma~2.4]{DRT}
for a general cohomogeneity one metric.

\begin{lem}\label{lem:ray}
Let $(M^4,g,f)$ be a complete cohomogeneity one
shrinking gradient Ricci soliton with invariant
potential, written as in \eqref{eq:generalmetric}.
Suppose that $[s_0,\infty)\subset I$.
Then
\begin{equation}\label{eq:raybound}
    \int_{s_0}^{\infty}\cS(s)\,ds<\infty,
    \qquad A(s)=\lambda s+O(1),
\end{equation}
and
\begin{equation}\label{eq:raymu}
    \log\mu(s)=-\frac{\lambda}{2}s^2+O(s)
\end{equation}
as $s\to+\infty$.
Moreover, if the metric is of the form
\eqref{eq:diag} or \eqref{eq:product},
then each warping function $w$ satisfies
\begin{equation}\label{eq:warping-growth}
    |\log w(s)|=O(\sqrt{s}).
\end{equation}
The same estimates hold on a negative ray
after reversing the arclength coordinate.
\end{lem}

\begin{proof}
Since the metric $g$ has the form
\eqref{eq:generalmetric} and $s$ denotes
the arclength coordinate on $I$,
\eqref{eq:gradientgrowth} implies that
\[
    |h(s)|\leq\lambda s+C
    \qquad(s\geq s_0),
\]
where we increase $C$ if necessary.
Let $v=A-\lambda s-C$.
By \eqref{eq:infinityA} and the definition
of $\cS$ in \eqref{eq:notations},
\[
    v'=\cS\geq0.
\]
If $v(s_1)>0$ at some $s_1\geq s_0$,
then for all $s\geq s_1$,
\[
    H=h-A\leq-v<0,\qquad
    v'=\cS\geq\frac{H^2}{3}\geq\frac{v^2}{3}.
\]
It follows that
\[
    0<\frac1{v(s)}
    \leq\frac1{v(s_1)}-\frac{s-s_1}{3},
\]
which is incompatible with a smooth solution
on the entire ray.
Hence $v\leq0$.
Since $v$ is nondecreasing,
\[
    \int_{s_0}^s\cS(t)\,dt
    =v(s)-v(s_0)\leq-v(s_0),
    \qquad v(s_0)\leq v(s)\leq0.
\]
This proves \eqref{eq:raybound}.
Now \eqref{eq:raymu} follows from integrating
$(\log\mu)'=-A$ and using \eqref{eq:raybound}.

Finally, since $w$ is a warping function,
$w'/w$ is one of the eigenvalues of $L_s$.
Thus
\[
    ((\log w)')^2
    =\left(\frac{w'}w\right)^2\leq\cS.
\]
Hence, by the Cauchy--Schwarz inequality,
\[
    |\log w(s)-\log w(s_0)|
    \leq(s-s_0)^{1/2}
    \left(\int_{s_0}^s\cS(t)\,dt\right)^{1/2},
\]
which gives \eqref{eq:warping-growth}
by \eqref{eq:raybound}.
\end{proof}

\begin{cor}\label{cor:ray}
Under the hypotheses of Lemma~\ref{lem:ray},
there exists a sequence $s_k\to\infty$
such that $\cS(s_k)\to0$.
For the diagonal metric \eqref{eq:diag},
along this sequence,
\begin{equation}\label{eq:rayflux}
    \mu(s_k)L_{ij}'(s_k)\to0
    \qquad\text{for all }i,j,
\end{equation}
where $L_{ij}=\log(a_i/a_j)$ is defined in
Lemma~\ref{lem:ratio}.
The sequence may be chosen outside any prescribed
locally finite subset of the regular interval.
The same conclusion holds along a sequence
towards a negative infinite endpoint.
\end{cor}

\begin{proof}
Since $\cS$ is a nonnegative continuous function,
\eqref{eq:raybound} implies that for each positive
integer $k$, the open set
\[
    \{s>k:\cS(s)<1/k\}
\]
is nonempty.
Now we choose $s_k$ there, avoiding the locally
finite subset.
By \eqref{eq:diagonalvars},
\[
    |L_{ij}'|
    =|\ell_i-\ell_j|\leq2\sqrt{\cS}.
\]
Then the corollary follows from this estimate
and \eqref{eq:raymu}.
\end{proof}

\subsection{Symmetry enhancement}

In this subsection, we show that every complete
simply connected noncompact four-dimensional
cohomogeneity one shrinking gradient Ricci soliton
admits an isometric cohomogeneity one action by
a compact connected Lie group with Lie algebra
$\mathfrak u(2)$.

Using the estimates established in the previous
subsection, we compare the warping functions of
the $\mathrm{SU}(2)$-invariant metrics and prove
that at least two of them must coincide.

Recall that for the diagonal metric
\eqref{eq:diag}, the functions
$L_{ij}=\log(a_i/a_j)$ satisfy \eqref{eq:ratio}.
We first establish the following comparison result.

\begin{lem}\label{lem:envelope}
Let $(M^4,g,f)$ be a complete simply connected noncompact shrinking gradient Ricci soliton with an isometric cohomogeneity one $\mathrm{SU}(2)$-action, invariant potential and diagonal metric \eqref{eq:diag}. Let 
\[
    U_j(s)=\max_{1\leq i\leq3}L_{ij}(s),\qquad\forall\, j\in\lbrace 1,2,3 \rbrace.
\]
Then $U_j\geq 0$ and $U_j$ is nonincreasing on the regular orbit interval $I$ for each $1\leq j\leq 3$. Moreover, if $I=\mathbb R$, then $U_j\equiv 0$.
\end{lem}

\begin{proof}
Since $L_{jj}=\log(a_i/a_i)=0$, we have $U_j\geq0$. For the monotonicity property of $U_j$, we need some regularity properties of $U_j$. For this, the diagonal metric \eqref{eq:diag} turns the soliton equations \eqref{eq:soliton} to an analytic ODE system of the metric coefficients and $f$ on $I$. Hence, the functions $L_{ij}=\log(a_i/a_j)$ are analytic. Now as the maximum of finitely many analytic functions, $U_j$ is continuous and piecewise smooth with one-sided derivatives everywhere on $I$.

On an interval where $U_j=L_{jj}$, we have $(\mu U_j')'=0$.
If $U_j=L_{ij}$ for $i\neq j$, then $x_i\geq x_j,x_k$, where $\lbrace i,j,k \rbrace=\lbrace 1,2,3 \rbrace$. Consequently,
\[
    x_i-x_j\geq0,\qquad
    x_i+x_j-x_k\geq x_j>0.
\]
By \eqref{eq:ratio}, 
\begin{equation}\label{eq:envelope}
    (\mu U_j')'
    =4\mu\frac{(x_i-x_j)(x_i+x_j-x_k)}
                 {x_1x_2x_3}\geq0
\end{equation}
with strict inequality wherever $U_j>0$
on this interval.

Suppose the maximizing branch changes at $s_*$
from $L_{pj}$ to $L_{qj}$. Then near $s_*$, we have
\[
    L_{qj}(s_*)-L_{pj}(s_*)=0
\]
and
\[
    L_{qj}(s)-L_{pj}(s)
    \begin{cases}
        \leq0, & s<s_*,\\
        \geq0, & s>s_*.
    \end{cases}
\]
This implies that $L_{qj}'(s_*)-L_{pj}'(s_*)\geq0$. Therefore,
\[
    \mu(s_*)U_j'(s_*+)
    \geq\mu(s_*)U_j'(s_*-).
\]
Combining this with \eqref{eq:envelope}, we obtain
that the function
\[
    s\longmapsto\mu(s)U_j'(s+)
\]
is nondecreasing.

Since $M$ is noncompact, the orbit space is
the line or the closed half-line.
In each case, we can choose the sequence $s_k$
in Corollary~\ref{cor:ray} outside the branch
switching set. At each such point,
\[
    |\mu(s_k)U_j'(s_k)|
    \leq2\mu(s_k)\sqrt{\cS(s_k)}\to0.
\]
Thus monotonicity gives $\mu(s)U_j'(s+)\leq0$
for all $s\in I$. In particular, this shows that $U_j$ is nonincreasing.

If $I=\mathbb R$, we can apply Corollary~\ref{cor:ray} at the negative endpoint to get the opposite inequality.
Hence, $\mu U_j'(s+)=0$ throughout $I$, which gives us that $U_j$ is constant. If that constant were positive, then the right-hand side of \eqref{eq:envelope} would be strictly
positive on any smooth active branch, contradicting $U_j$ being a constant. Thus, $U_j\equiv0$.
\end{proof}

Now we can improve the symmetry from
$\mathrm{SU}(2)$ to $\mathrm{SO}(4)$ if the
orbit space is a line or a closed half-line
with a fixed point as the singular orbit.

\begin{lem}\label{lem:round}
Let $(M^4,g,f)$ be a complete simply connected
noncompact shrinking gradient Ricci soliton
with an isometric cohomogeneity one
$\mathrm{SU}(2)$-action, invariant potential
and diagonal metric \eqref{eq:diag}.
Suppose that the action has a fixed point at
$s=0$, or that the orbit space is $\mathbb R$.
Then
\[
    a_1=a_2=a_3=:a,
    \qquad g=ds^2+a(s)^2g_{S^3},
\]
where $g_{S^3}=\sum_i\sigma_i^2$ is the
unit round metric.
\end{lem}

\begin{proof}
For a fixed point at $s=0$, the smoothness
conditions \eqref{eq:fixedsmooth} give
\[
    a_i(s)=s+O(s^3),\qquad
    a_i'(s)=1+O(s^2),
    \qquad i=1,2,3,
\]
as $s\to0$.
Thus
\[
    L_{ij}(s)=O(s^2),\qquad
    L_{ij}'(s)=O(s),\qquad
    \mu(s)=O(s^3).
\]
In particular, $U_j(s)\to0$ as $s\to0$.
By Lemma~\ref{lem:envelope},
\[
    0\leq U_j(s)\leq
    \lim_{t\to0}U_j(t)=0
\]
for every $j$.
If the orbit space is a line, then
Lemma~\ref{lem:envelope} directly shows that
$U_j\equiv0$ for each $j$.

Note that $U_j=0$ implies that
$L_{ij}\leq U_j=0$ for all $i,j$.
Thus we obtain $a_1=a_2=a_3$ in both cases.
\end{proof}

If the cohomogeneity one action has a bolt
as a singular orbit, then we can improve
the $\mathrm{SU}(2)$ symmetry to
$\mathrm U(2)$ symmetry.

\begin{lem}\label{lem:noncompactbolt}
Let $(M^4,g,f)$ be a complete simply connected
noncompact shrinking gradient Ricci soliton
with an isometric cohomogeneity one
$\mathrm{SU}(2)$-action, invariant potential
and diagonal metric \eqref{eq:diag}.
Suppose that the action has a bolt at $s=0$,
with $a_1$ as the collapsing coefficient.
Then
\begin{equation}\label{eq:noncompact-order}
    0<a_1(s)<a_2(s)=a_3(s)
    \qquad\text{for all }s>0.
\end{equation}
Moreover, writing $a=a_1$ and $b=a_2=a_3$,
the quotient $Q=a/b$ is strictly increasing
on $(0,\infty)$.
\end{lem}

\begin{proof}
Since $a_1$ is the collapsing coefficient,
the smoothness conditions \eqref{eq:boltsmooth}
imply that
\[
    a_1(s)=ns+O(s^3),\qquad
    a_2(0)=a_3(0)=b_0>0,
\]
where $-n$ is the normal Euler number,
up to orientation.
For $j=2,3$, we have
\[
    L_{1j}(s)\to-\infty,\qquad
    L_{23}(s),L_{32}(s)\to0
    \qquad\text{as }s\to0.
\]
It follows that $U_2,U_3\to0$ at the bolt.
By Lemma~\ref{lem:envelope}, we have
$U_2=U_3=0$ on $(0,\infty)$.
Hence
\[
    a_1\leq a_2,\qquad a_3\leq a_2,\qquad
    a_1\leq a_3,\qquad a_2\leq a_3.
\]
This proves $a_2=a_3=b\geq a_1=a$.
Let
\[
    \ell=\log(a/b)\leq0.
\]
Then equation \eqref{eq:ratio} reduces to
\begin{equation}\label{eq:noncompactell}
\begin{aligned}
    (\mu\ell')'
    &=\frac{4\mu}{b^2}(e^{2\ell}-1),\\
    \ell''+(\log\mu)'\ell'
    &=\frac4{b^2}(e^{2\ell}-1).
\end{aligned}
\end{equation}
If $\ell(s_*)=0$ at an interior point, then
$\ell'(s_*)=0$.
With $\mu,b$ viewed as fixed smooth coefficient
functions on $(0,\infty)$, uniqueness for
the second-order ODE \eqref{eq:noncompactell}
gives $\ell\equiv0$.
This contradicts $\ell(s)\to-\infty$ at the bolt.
Thus $a<b$.

Since $\ell<0$, the first equation in
\eqref{eq:noncompactell} shows that
$\mu\ell'$ is strictly decreasing.
Moreover, there is a sequence on which
$\mu\ell'$ tends to zero by
Corollary~\ref{cor:ray}.
Therefore, $\mu\ell'>0$ at every regular point.
In particular, this implies that
$Q'=Q\ell'>0$ on $(0,\infty)$.
\end{proof}

The preceding lemmas show that in each of the
three $\mathrm{SU}(2)$ cases, the soliton metric
admits additional symmetries. Together with the fact that the product action on $S^2\times\mathbb R^2$ already has Lie algebra
$\mathfrak u(2)$, this leads to the following
symmetry enhancement result.

\begin{prop}\label{prop:symmetry}
Let $(M^4,g,f)$ be a simply connected complete noncompact
four-dimensional shrinking gradient Ricci soliton with an isometric cohomogeneity one action by a compact connected Lie group. Then $(M^4,g,f)$ admits an effective isometric cohomogeneity one action by a compact connected Lie group with Lie algebra $\mathfrak u(2)$.
\end{prop}

\begin{proof}
By Lemma~\ref{lem:lift}, we can choose an invariant
soliton potential.
By the classification of cohomogeneity one
actions in Lemma~\ref{lem:noncompactactions},
after reducing the acting group without changing
its orbits and passing to a covering group if
necessary, it suffices to consider the four
actions listed in Table~\ref{tab:noncompact}.

In the $\mathrm{SO}(3)\times\mathrm{SO}(2)$-
invariant case, the Lie algebra of the action
group satisfies
\[
    \mathfrak{so}(3)\oplus\mathfrak{so}(2)
    \simeq\mathfrak{su}(2)\oplus\mathbb R
    \simeq\mathfrak u(2).
\]

For the $\mathrm{SU}(2)$-invariant cases,
if there is a fixed point or the orbit space
is a line, then Lemma~\ref{lem:round} gives
a round orbit metric.
The standard action of
$\mathrm U(2)\subset\mathrm{SO}(4)$
on $S^3\subset\mathbb C^2$ preserves this
metric, acts transitively on each sphere,
and extends smoothly over the fixed point
in the former case.

Finally, if the $\mathrm{SU}(2)$-action has a bolt,
Lemma~\ref{lem:noncompactbolt} shows that
\begin{equation}\label{eq:noncompact-biaxial}
    g=ds^2+a^2\sigma_1^2
      +b^2(\sigma_2^2+\sigma_3^2),
    \qquad 0<a<b.
\end{equation}
By \cite[Remark~3.2]{Donovan}, the metric $g$ is
$\mathrm{U}(2)$-invariant. The standard
$\mathrm{U}(2)$-action on $\mathcal O(-n)$ has
the same orbits as the original $\mathrm{SU}(2)$-action
and has finite kernel. Passing to the effective
quotient therefore yields the desired cohomogeneity
one action by a compact connected Lie group with
Lie algebra $\mathfrak u(2)$.
\end{proof}

\subsection{Proof of Theorem~\ref{thm:noncompact}}

In this subsection, we complete the proof of
Theorem~\ref{thm:noncompact}.
The classification of the universal Riemannian
coverings follows directly from the symmetry
enhancement in Proposition~\ref{prop:symmetry}
and the classification result of Dung, Ribeiro
and Tran \cite[Theorem~B and Remark~3]{DRT}.
Hence, it remains to show that neither the
Gaussian shrinker nor the FIK shrinker admits
a nontrivial smooth quotient carrying a
gradient shrinking soliton structure.

\begin{lem}\label{lem:noquotient}
Neither the Gaussian shrinker on $\mathbb R^4$
nor the FIK shrinker on $\mathcal O(-1)$ admits
a nontrivial smooth isometric quotient carrying
a gradient shrinking soliton structure.
\end{lem}

\begin{proof}
Suppose that $(M,g,f)$ is a gradient shrinking
Ricci soliton such that $(M,g)$ is a smooth
isometric quotient of the Euclidean space
$(\mathbb R^4,g_{\mathrm{Euc}})$ by a group
$\Gamma$.
Let $\pi:\mathbb R^4\to M$ be the covering map
and set $\widetilde f=f\circ\pi$.
Then $\widetilde f$ is $\Gamma$-invariant
and satisfies
\[
    \nabla^2\widetilde f=\lambda g_{\mathrm{Euc}}.
\]
Consequently,
\[
    \widetilde f(x)=\frac{\lambda}{2}|x-x_0|^2+C
\]
for some $x_0\in\mathbb R^4$ and $C\in\mathbb R$.
Since $\lambda>0$, the function $\widetilde f$
has a unique minimum point $x_0$.
By the $\Gamma$-invariance of $\widetilde f$,
every element of $\Gamma$ fixes $x_0$.
Since $\Gamma$ acts freely on $\mathbb R^4$,
it must be trivial.

Suppose now that $(M,g,f)$ is a gradient shrinking
Ricci soliton such that $(M,g)$ is a smooth
isometric quotient of the FIK shrinker
$(N,g_{\mathrm{FIK}})$ by a group $\Gamma'$,
where $N=\mathcal O(-1)$.
Let $\pi:N\to M$ be the covering map and
set $\widetilde f=f\circ\pi$.
Then $\widetilde f$ is $\Gamma'$-invariant
and satisfies
\[
    \Ric_{g_{\mathrm{FIK}}}
    +\nabla^2\widetilde f=\lambda g_{\mathrm{FIK}}.
\]

Let $f_{\mathrm{FIK}}$ denote the standard soliton
potential of the FIK shrinker, with shrinking
constant $\lambda_0$.
Subtracting the two soliton equations gives
\[
    \nabla^2(\widetilde f-f_{\mathrm{FIK}})
    =(\lambda-\lambda_0)g_{\mathrm{FIK}}.
\]
Since the zero section $B\simeq S^2$ is a compact
complex submanifold of the FIK shrinker,
it is minimal.
Taking the tangential trace of the above
identity along $B$ and integrating over $B$
give
\[
    0=2(\lambda-\lambda_0)\operatorname{Vol}(B).
\]
Hence $\lambda=\lambda_0$, and therefore
\[
    \nabla^2(\widetilde f-f_{\mathrm{FIK}})=0.
\]
Thus $\nabla(\widetilde f-f_{\mathrm{FIK}})$
is a parallel vector field on $N$.

We claim that $N$ admits no nonzero parallel vector field.
Otherwise, by the de Rham decomposition theorem, $N$ would
split isometrically as $P^3\times\mathbb R$, where $P$ is a
complete simply connected gradient shrinking Ricci soliton.
By the classification of three-dimensional gradient
shrinking Ricci solitons \cite[Theorem 1.1]{Zhang2009},
$N$ would be diffeomorphic to $\mathbb R^4$, $S^3\times\mathbb R$, or $S^2\times\mathbb R^2$. However, none of these manifolds is diffeomorphic to $\mathcal O(-1)$, which is a contradiction.
It follows that
\[
    \widetilde f=f_{\mathrm{FIK}}+C
\]
for some constant $C$.

The minimum set of $f_{\mathrm{FIK}}$ is precisely
the zero section $B\simeq S^2$ \cite{FIK}.
Since $\widetilde f$ is $\Gamma'$-invariant,
$\Gamma'$ preserves $B$ and acts freely on it.
Moreover, by Wylie's theorem
\cite[Theorem~1.1]{Wylie}, $\Gamma'$ is finite.
Hence
\[
    2=\chi(B)=|\Gamma'|\chi(B/\Gamma').
\]
If $\Gamma'$ is nontrivial, then $|\Gamma'|=2$
and $B/\Gamma'$ is diffeomorphic to
$\mathbb{RP}^2$.

Let $q:B\to B/\Gamma'$ be the induced double
covering, and let $\nu$ and $\bar\nu$ denote
the normal bundles of $B$ in $N$ and
$B/\Gamma'$ in $M$, respectively.
The differential of $\pi$ induces a bundle
isomorphism
\[
    \nu\simeq q^*\bar\nu.
\]
By naturality of the Stiefel--Whitney classes,
\begin{align*}
    \langle w_2(\nu),[B]_2\rangle
    &=\langle q^*w_2(\bar\nu),[B]_2\rangle\\
    &=\langle w_2(\bar\nu),q_*[B]_2\rangle\\
    &=0,
\end{align*}
where the last equality follows from
$q_*[B]_2=0$ with $\mathbb Z_2$ coefficients.

On the other hand, $\nu$ is the underlying
real two-plane bundle of $\mathcal O(-1)$,
which shows that
\[
    \langle w_2(\nu),[B]_2\rangle
    =\langle e(\nu),[B]\rangle\bmod 2=1.
\]
This is a contradiction.
Therefore, $\Gamma'$ is trivial.
\end{proof}

We are now in a position to complete the proof
of Theorem~\ref{thm:noncompact}.

\begin{proof}[Proof of Theorem~\ref{thm:noncompact}]
Let $\pi:(N,\widetilde g)\to(M,g)$ be the
universal Riemannian covering and set
$\widetilde f=f\circ\pi$.
By Lemma~\ref{lem:lift}, the covering is finite
and $(N,\widetilde g,\widetilde f)$ is a simply
connected complete noncompact shrinking
gradient Ricci soliton.
Moreover, $(N,\widetilde g)$ admits an effective
isometric cohomogeneity one action by a compact
connected Lie group.

By Proposition~\ref{prop:symmetry},
$(N,\widetilde g)$ admits an effective isometric
cohomogeneity one action by a compact connected
Lie group locally isomorphic to $\mathrm U(2)$.
By Lemma~\ref{lem:lift}, we may choose a soliton
potential invariant under this action.

Now we can apply the classification of Dung,
Ribeiro and Tran \cite[Theorem~B and Remark~3]{DRT}
to conclude that, up to scaling,
$(N,\widetilde g)$ is isometric to one of
\[
    (\mathbb R^4,g_{\mathrm{Euc}}),\qquad
    S^3\times\mathbb R,\qquad
    S^2\times\mathbb R^2,\qquad
    (\mathcal O(-1),g_{\mathrm{FIK}}).
\]

If $(N,\widetilde g)$ is the Gaussian shrinker
or the FIK shrinker, then
Lemma~\ref{lem:noquotient} implies that
the deck group is trivial.
Hence $\pi$ is an isometry and $M$ is simply
connected.
\end{proof}

\subsection{Proof of Theorem~\ref{thm:AC}}

In this subsection, we prove
Theorem~\ref{thm:AC} as an application of
Theorem~\ref{thm:noncompact}.
Using the isometry extension theorem of
Kotschwar and Wang \cite{KWiso}, we show that
the homogeneity of the asymptotic link induces
a global isometric cohomogeneity one action
on the universal Riemannian cover of the soliton.
Then we can apply our classification result
to identify the soliton.

We begin with the following proposition,
which holds in arbitrary dimension.

\begin{prop}\label{prop:ACsym}
Let $(M^n,g,f)$ be a connected complete
shrinking gradient Ricci soliton with an
asymptotically conical end $E$ whose link
$(\Sigma,g_\Sigma)$ is homogeneous.
Then its universal Riemannian cover
$(N,\widetilde g)$ has an asymptotically
conical end with homogeneous link and admits
an effective isometric cohomogeneity one
action by a compact connected Lie group.
\end{prop}

\begin{proof}
Let $\pi:N\to M$ be the universal covering.
By Wylie's theorem \cite{Wylie}, $\pi$ is finite.
A connected component $V$ of $\pi^{-1}(E)$
is a finite cover of $E$ and, after truncation
if necessary, is an end of $N$.

Let
\[
    \Phi:(R_0,\infty)\times\Sigma\to E
\]
be an asymptotically conical parametrization
satisfying \eqref{eq:AC}.
Since the radial interval is contractible,
we can identify the covering $\pi|_V:V\to E$
with
\[
    (R_0,\infty)\times\widehat\Sigma
    \longrightarrow(R_0,\infty)\times\Sigma,
\]
\[
    (r,\widehat\theta)
    \longmapsto(r,q(\widehat\theta)),
\]
where $q:\widehat\Sigma\to\Sigma$ is a
connected finite covering.
Thus there exists a diffeomorphism
\[
    \widehat\Phi:
    (R_0,\infty)\times\widehat\Sigma\to V
\]
such that $\pi\circ\widehat\Phi=\Phi\circ(\mathrm{Id}\times q)$. Since $\mathrm{Id}\times q$ commutes with
dilations, \eqref{eq:AC} implies that
\begin{align*}
    t^{-2}\rho_t^*\widehat\Phi^*\widetilde g
    &=(\mathrm{Id}\times q)^*
      \left(t^{-2}\rho_t^*\Phi^*g\right)\\
    &\to dr^2+r^2q^*g_\Sigma
    \qquad\text{in }C^\infty_{\mathrm{loc}}.
\end{align*}
Thus $V$ is asymptotically conical with link
$(\widehat\Sigma,\widehat g_\Sigma)$,
where $\widehat g_\Sigma=q^*g_\Sigma$.

Now we claim that the lifted link is homogeneous.
Since the full compact group is transitive and its identity component has the same orbit dimension, the identity component of $\operatorname{Isom}(\Sigma,g_\Sigma)$ is transitive.
If $\mathfrak k(\Sigma)$ denotes the Lie
algebra of Killing fields, then
\[
    \operatorname{span}
    \{X(\theta):X\in\mathfrak k(\Sigma)\}
    =T_\theta\Sigma.
\]
Every such field has a unique $q$-related
lift $\widehat X$, given by
\[
    \widehat X(\widehat\theta)
    =(dq_{\widehat\theta})^{-1}
      X(q(\widehat\theta)).
\]
The lift is Killing for $\widehat g_\Sigma$
since $q$ is a local isometry.
Since $\Sigma$ is compact and $q$ is a finite
covering, $\widehat\Sigma$ is also compact,
which implies that every lifted vector field
$\widehat X$ is complete.
Moreover,
\[
    \operatorname{span}
    \{\widehat X(\widehat\theta):
      X\in\mathfrak k(\Sigma)\}
    =T_{\widehat\theta}\widehat\Sigma.
\]
Hence
\[
    G=\operatorname{Isom}
    (\widehat\Sigma,\widehat g_\Sigma)^0
\]
is a compact connected group acting transitively.

By \cite[Theorem~1.1]{KWiso}, there exist an
end $W\subset V$, a constant $R_1\geq0$,
and a diffeomorphism
\[
    \Psi:W\to(R_1,\infty)\times\widehat\Sigma
\]
such that the map
\[
    \gamma\longmapsto\phi_\gamma
    :=\Psi^{-1}\circ(\mathrm{Id}\times\gamma)
      \circ\Psi
\]
defines an isomorphism from
$\operatorname{Isom}
(\widehat\Sigma,\widehat g_\Sigma)$ onto
$\operatorname{Isom}(W,\widetilde g|_W)$.
In particular, $G$ acts isometrically on $W$
with orbits of dimension $n-1$.

Since $N$ is simply connected, the
inclusion-induced homomorphism
$\pi_1(W)\to\pi_1(N)$ is surjective.
Then \cite[Theorem~1.2]{KWiso} shows that
the isometries $\phi_\gamma$ extend uniquely
to global isometries $\widetilde\phi_\gamma$
of $N$.
Uniqueness of an isometry with prescribed
restriction to an open set implies that
\begin{equation}\label{eq:AC-extension}
\begin{aligned}
    \widetilde\phi_{\gamma_1\gamma_2}
    &=\widetilde\phi_{\gamma_1}
      \circ\widetilde\phi_{\gamma_2},\\
    \widetilde\phi_\gamma=\mathrm{Id}
    &\Longrightarrow\gamma=1.
\end{aligned}
\end{equation}

Fix a point $p\in W$.
Since $\widetilde\phi_\gamma$ agrees with
$\phi_\gamma$ on $W$, both
$\widetilde\phi_\gamma(p)$ and
$d\widetilde\phi_\gamma|_p$ depend smoothly
on $\gamma$.
For the isometry group
$\operatorname{Isom}(N,\widetilde g)$,
its topology is determined by the value
and differential of an isometry at a given
point.
Thus the homomorphism
\[
    \Xi:G\to\operatorname{Isom}(N,\widetilde g),
    \qquad\gamma\mapsto\widetilde\phi_\gamma
\]
is continuous.
Since a continuous homomorphism between
Lie groups is smooth, $\Xi$ is smooth.
By \eqref{eq:AC-extension}, the homomorphism
$\Xi$ is injective.
Hence, we obtain an effective isometric action
of the compact connected Lie group $G$ on $N$.

The above discussion shows that $G$ acts transitively on $\widehat\Sigma$, from which we can get its orbits in $W$ have dimension $n-1$. Then the principal orbit of $G$ action on $N$ has dimension at least $n-1$. If there exists an $n$-dimensional orbit, then such an orbit is open in $N$ and, by compactness of $G$, also closed.
Since $N$ is connected and noncompact, this is impossible.
Therefore, the principal orbit dimension is
exactly $n-1$ and the action is of cohomogeneity
one.
\end{proof}

Now we can complete the proof of
Theorem~\ref{thm:AC}.

\begin{proof}[Proof of Theorem~\ref{thm:AC}]
Let $\pi:(N,\widetilde g)\to(M,g)$ be the
universal Riemannian covering and set
$\widetilde f=f\circ\pi$.
By Proposition~\ref{prop:ACsym},
$(N,\widetilde g,\widetilde f)$ is a complete
noncompact shrinking gradient Ricci soliton
with an asymptotically conical end and admits
an effective isometric cohomogeneity one action
by a compact connected Lie group.

Since $N$ is simply connected, we can apply
Theorem~\ref{thm:noncompact} to get $(N,\widetilde g)$ is isometric to one of the Gaussian shrinker, the round
cylinders $S^3\times\mathbb R$ and $S^2\times\mathbb R^2$, or the FIK shrinker up to scaling. By the smooth conical convergence in \eqref{eq:AC}, we have
\[
    |\Rm_{\widetilde g}|=O(r^{-2})
\]
along the asymptotically conical end, where $r$
is the radial coordinate of the asymptotic cone.
In particular, the scalar curvature tends
to zero along this end. Since the two cylinders have constant positive scalar curvature, this implies that
$(N,\widetilde g)$ is isometric to either the Gaussian shrinker or the FIK shrinker up to scaling.

By Lemma~\ref{lem:noquotient}, neither of these
two models admits a nontrivial smooth quotient
carrying a gradient shrinking Ricci soliton
structure.
Consequently, $\pi$ is an isometry, and the
desired conclusion follows.
\end{proof}

\appendix
\section{The algebraic comparison at a fixed point}\label{app:comparison}
We prove the pointwise inequality in Lemma \ref{lem:fixedbarrier}. Throughout the calculation assume
\[
 1/3<S<1,\qquad 0<\nu<1-S,\qquad w=1+\vartheta<0,
\]
and use the biaxial variables from Section 4. Define
\[
 k=\frac1{3S-1},\qquad l=k-\frac1{2S},\qquad \psi(S)=\frac{(3S-1)^{1/3}}{\sqrt S}.
\]
Then $\psi_S/\psi=l$. By \eqref{eq:Snubix},
\[
 \frac{\dot\psi}{\psi}=2\nu l,\quad
 \frac{\ddot\psi}{\psi}=4\nu^2(l_S+l^2)+(4V\nu-8(1-S))l.
\]
Consequently, using $V=K-\vartheta$ and $\eta=\nu/S$,
\begin{align*}
 \frac{S\mathscr M\psi}{\psi}
 &=S\Big[4\nu^2(l_S+l^2)+(4V\nu-8(1-S))l\\
 &\hspace{3em}+(4\nu/S-2K)2\nu l+2(2\nu/S+\vartheta)(1-\vartheta)\Big]\\
 &=k_0+k_1\nu+k_2\nu^2+(6S-k_3\nu)w-2Sw^2=:\Omega,
\end{align*}
where
\begin{align*}
 k_0&=4-8S-8S(1-S)k, &k_1&=6+4Sk,\\
 k_2&=-1/S+4k-8Sk^2, &k_3&=2+4Sk.
\end{align*}
It suffices to show $\Omega<0$.

\subsection{The interval \texorpdfstring{$1/3<S\leq1/2$}{}}
Completing the square in $w$ gives
\[
 \Omega\leq k_0+k_1\nu+k_2\nu^2+\frac{(6S-k_3\nu)^2}{8S}
 =\gamma_0+\gamma_1\nu+\gamma_2\nu^2,
\]
where
\begin{align*}
 \gamma_0&=-\frac{5S^2-15S+8}{2(3S-1)},&
 \gamma_1&=\frac{7S-3}{3S-1},&
 \gamma_2&=\frac{15S^2-6S-1}{2S(3S-1)^2}.
\end{align*}
In the stated interval,
\[
 15S^2-6S-1\leq -1/4<0,\qquad 5S^2-15S+8\geq7/4>0.
\]
Also
\[
 \gamma_0+(1-S)\gamma_1=-\frac{19S^2-35S+14}{2(3S-1)}<0,
\]
since $19S^2-35S+14\geq5/4>0$ there. Thus, for $0<\nu<1-S$,
\[
 \Omega\leq\max\{\gamma_0,\gamma_0+(1-S)\gamma_1\}+\gamma_2\nu^2<0.
\]

\subsection{The interval \texorpdfstring{$1/2\leq S<1$}{}}
We have
\[
 6S-k_3\nu\geq6S-k_3(1-S)=\frac{2(7S-1)(2S-1)}{3S-1}\geq0.
\]
Since $w<0$, $\Omega\leq F_0(\nu):=k_0+k_1\nu+k_2\nu^2$. This quadratic is strictly concave because
\[
 k_2=-\frac{5S^2-2S+1}{S(3S-1)^2}<0.
\]
Let $t=2S-1\in[0,1)$. Direct expansion yields
\begin{align*}
 2S(3S-1)^2 F_0'(1-S)&=t(15+30t+19t^2)\geq0,\\
 16S(3S-1)^2 F_0(1-S)&=-(1-4t)^2(3+8t)-t^2(30+8t+119t^2)<0.
\end{align*}
By concavity, $F_0'(\nu)\geq F_0'(1-S)\geq0$ on $[0,1-S]$. Hence
\[
 \Omega\leq F_0(\nu)\leq F_0(1-S)<0.
\]
This completes the proof of $\mathscr M\psi<0$ in both ranges.

\end{document}